\documentclass[11pt]{amsart}
\usepackage[T1]{fontenc}
\usepackage{lmodern}
\usepackage{xcolor}
\usepackage[margin=1in]{geometry}
\usepackage{amsmath,amssymb,amsthm,mathtools}
\usepackage{graphicx,booktabs}
\graphicspath{{figures/}{output/figures/}}
\usepackage{microtype,needspace}
\usepackage[hidelinks]{hyperref}
\numberwithin{equation}{section}
\newtheorem{theorem}{Theorem}[section]
\newtheorem{proposition}[theorem]{Proposition}
\newtheorem{lemma}[theorem]{Lemma}
\newtheorem{corollary}[theorem]{Corollary}
\theoremstyle{definition}
\newtheorem{example}[theorem]{Example}
\newtheorem{remark}[theorem]{Remark}
\newcommand{\SL}{\operatorname{SL}}
\newcommand{\spr}{\operatorname{spr}}
\newcommand{\T}{\mathbb T}
\newcommand{\CC}{\mathbb C}
\newcommand{\R}{\mathbb R}
\newcommand{\Q}{\mathbb Q}
\newcommand{\Z}{\mathbb Z}
\newcommand{\CP}{\mathbb{CP}}
\newcommand{\cO}{\mathcal O}
\newcommand{\htop}{h_{\mathrm{top}}}
\newcommand{\hhom}{h_{\mathrm{hom}}}
\newcommand{\id}{\operatorname{id}}
\DeclareMathOperator{\Int}{Int}
\DeclareMathOperator{\Area}{Area}
\newcommand{\Dtwo}[1]{\left\|\bigwedge\nolimits^2 D#1\right\|_{\infty}}
\begin{document}
\title[Entropy in Kummer mapping classes]{Entropy realization, reduction, and nonattainment\ in Kummer mapping classes}
\author{Zhijing Wendy Wang}
\address[Wang]{Department of Mathematics, University of Chicago, Chicago, IL 60637, USA}
\author{Amie Wilkinson}
\address[Wilkinson]{Department of Mathematics, University of Chicago, Chicago, IL 60637, USA}
\email{wilkinso@math.uchicago.edu}
\date{October 5, 2026}
\begin{abstract} 
%{\color{red} \bf Preliminary draft: please do not circulate.}
We explore dynamical properties of diffeomorphisms in the  Kummer mapping classes constructed
by Farb and Looijenga in \cite{FarbLooijenga2025}, with a focus on the {\em Smale diffeomorphisms}:
$C^1$-structurally stable diffeomorphisms with $0$-dimensional nonwandering set.
The main question we address is
{\em When does a fixed Farb--Looijenga (FL) class contain a Smale diffeomorphism $f$ whose topological and homological entropies coincide (i.e. $\htop(f) = \hhom(f)$)
?}
We obtain the following partial answers.
\begin{itemize}
    \item Some of the FL mapping classes (those admitting an {\em isentropic factorization}) 
    have Smale representatives with topological entropy equal to those of the representatives constructed  in \cite{FarbLooijenga2025}. For some of these classes, the equality $\htop(f) = \hhom(f)$ holds, and thus these Smale diffeomorphisms minimize entropy in their mapping classes.
    \item  There are FL mapping classes such that every Axiom A (and thus every Smale) representative $f$ has $\htop(f) > \hhom(f)$.
    \item There are FL mapping classes with Smale representatives whose entropy is strictly less than that of the representatives constructed in \cite{FarbLooijenga2025}. Moreover,  the gap above homological entropy can be arbitrarily smaller than the predicted lower bound in \cite[Conjecture~1.3]{FarbLooijenga2025}.
\end{itemize}
 
\end{abstract}
\maketitle
\begingroup
\small
\vspace*{-18pt}
\tableofcontents
\endgroup

\section{Introduction}
This paper revisits old questions about entropy, structural stability and homology in the context of  diffeomorphisms of the smooth Kummer variety.  The basic underlying question,  articulated by Shub and Sullivan in 1975~\cite[\S4, p.~131]{ShubSullivan1975} and further elucidated by Shub in \cite[\S4.2, Problem~11, p.~114]{ShubICM},  is the following: {\em Fix an isotopy class of diffeomorphisms of a closed manifold: does there exist a {\em simplest} diffeomorphism in this class?}

Depending on the context, there are many sensible interpretations of ``simplest diffeomorphism''
$f$ in this question (for example, minimizing energy or the Lipschitz constant for a chosen
Riemannian metric~\cite{EellsSampson1964,Thurston1998}); the one we adopt here is dynamical.
A first reasonable requirement is that the orbit-based complexity, measured by the topological
entropy $\htop(f)$, be as small as possible. This immediately runs up against the question
(open in general) of whether such an entropy minimizer even exists in a given class.

A second natural notion of dynamical simplicity is hyperbolicity of $f$, or more precisely
the Axiom A hypothesis of Smale's spectral decomposition theorem~\cite[Theorem~6.2]{Smale1967}.
With the additional no cycles hypothesis, one obtains a filtration of the manifold very similar
to the filtration of a gradient flow in Morse theory~\cite{Smale1970}. For such a diffeomorphism,
the fixed equilibria of Morse theory are replaced by hyperbolic periodic orbits, attractors,
repellors, and generalized horseshoes, whose dynamics can be understood symbolically;
in Smale's decomposition, all other orbits accumulate on these hyperbolic pieces.

If an additional condition called strong transversality holds, an Axiom A+no cycles diffeomorphism
$f$ is {\em $C^1$-structurally stable}: any diffeomorphism sufficiently $C^1$-close to $f$ is
topologically conjugate to $f$ via a homeomorphism (in particular, its entropy does not change
under perturbation)~\cite{Robbin1971,Robinson1976}.  Ma\~n\'e~\cite{Mane} proved the converse,
so these combined properties characterize $C^1$ structural stability; we will refer to them
simply as {\em structural stability}.

A final notion of simplicity is the property that the nonwandering set of $f$ be $0$-dimensional.
Many diffeomorphisms that are simple in other ways, including the two we just listed, do not
satisfy this property: for example, if $A\in \operatorname{GL}(d,\Z)$ induces a hyperbolic
linear automorphism of $\T^d$, then $A$ is both structurally stable and an entropy minimizer
in its isotopy class, but its nonwandering set is all of $\T^d$.  Nonetheless, this property
adds an additional measure of dynamical simplicity in our context: when the nonwandering set
of a structurally stable diffeomorphism $f$ is $0$-dimensional, each transitive component of
positive entropy can be exactly encoded by a subshift of finite type~\cite{Bowen1970}, whose
entropy is the logarithm of the spectral radius of a $0$--$1$ transition matrix.
All other orbits of $f$ are either periodic or wandering (transient).
We call a diffeomorphism that is structurally stable, with a $0$-dimensional nonwandering set, a {\em Smale diffeomorphism}.

Can one minimize entropy within an isotopy class while retaining these structural properties? In the setting we consider here, the answer is sometimes, but not always. To  address this question requires tools for bounding the entropy of a diffeomorphism $f$, from both above and below.  For a lower bound, we use the induced action on homology induced by $f$.

To this end, we define the {\em homological spectral radius} of a diffeomorphism $f$ of a closed manifold $M$ by
\[
 \rho_{\mathrm{hom}}(f)
:=\max_k\spr \left(f_*\colon H_k(M;\R)\longrightarrow H_k(M;\R)\right)
\]
and the {\em homological entropy of $f$ by:}
\[
 \hhom(f):=\log\rho_{\mathrm{hom}}(f).
\]
Shub conjectured that for any $C^1$ diffeomorphism of a closed manifold, the inequality 
\[
 \htop(f)\ge \hhom(f)
\]
holds \cite[\S V]{Shub}, where $\htop(f)$ is the topological entropy of $f$.{\color{red}\footnote{Very recently, a preprint by OpenAI claims that the conjecture is not true for a non-invertible $C^1$-map~\cite[Theorem~1.1]{OpenAI2026}.}}  Yomdin \cite{Yomdin1987} proved this inequality for all smooth ($C^\infty$) diffeomorphisms. 

There are several natural questions raised by Yomdin's result, including:
\begin{itemize}
\item[-] Is the homological entropy $\hhom(f)$ equal to the infimum of topological entropies within the smooth isotopy class of $f$?
\item[-] Is $\hhom(f)$ realized by a diffeomorphism smoothly isotopic to $f$? 
\item[-] If so, can this diffeomorphism be chosen to be structurally
stable?  Or a Smale diffeomorphism?
\end{itemize}
Recently, Farb and Looijenga \cite{FarbLooijenga2025} have partially answered the
second question for the smooth Kummer variety $X$.  For each $A\in\SL(4,\Z)$,
%congruent to the identity
%mod 2, 
they construct a smooth diffeomorphism $F_A\colon X\to X$ with notable properties. Their construction begins with the induced toral
automorphism $a_A\colon  \T^4\to\T^4$,
passes to the quotient by $x\mapsto-x$, and then resolves the sixteen
singularities. We detail this construction in Section~\ref{subsec:FLconst} below.  They prove in \cite[Theorem~1.1]{FarbLooijenga2025} that
\[
  \htop(F_A)=\htop(a_A);
\]
for a toral automorphism, the latter entropy equals
$\hhom(a_A)$~\cite{Bowen1971}.

When the maximum defining $\hhom(a_A)$ is attained in degree $k=2$, it
follows that $\hhom(F_A)=\hhom(a_A)=\htop(F_A)$,
and therefore $F_A$ minimizes topological entropy in its isotopy
class.  By contrast, when
\[
  \hhom(F_A)<\hhom(a_A),
\]
the distinguished representative $F_A$ does not realize the
homological entropy of its K3 mapping class.  This leaves open both
the value of the infimum of entropy in the class and the existence of a
representative realizing the homological lower bound.

The Farb--Looijenga construction agrees with the toral dynamics
outside arbitrarily small neighborhoods of  sixteen exceptional
spheres, but it does not itself produce an Axiom~A representative.
This further motivates the structurally stable realization problem studied
here.
 
In this paper, we further explore these questions for the Farb--Looijenga maps $F_A$. 
For the K3 surface, we produce infinitely many  $A\in \SL(4,\Z)$ congruent to $I \pmod2$ with the following properties:
\begin{enumerate}
    \item there exists a  Smale diffeomorphism isotopic to $F_A$ with entropy $\htop(F_A)$
    (Theorem~\ref{thm:mainrealization});
    \item there exists a Smale diffeomorphism isotopic to $F_A$ with entropy $<\htop(F_A)$ (Theorem~\ref{thm:main});
    \item there does not exist an Axiom A diffeomorphism $f$ isotopic to $F_A$ with $\htop(f)=\hhom(F_A)$ (Theorem~\ref{thm:axiomAobstruction}).
\end{enumerate}
All three conclusions may hold in the same family; see Proposition~\ref{prop:Pn-quantitative} and Theorem~\ref{thm:axiomAobstruction}.

\subsection{Realizing the distinguished entropy}
We first fix some notation. For a real matrix $C$, let $|C|$ denote
its entrywise absolute value. If $A\in\mathrm{GL}(n,\Z)$ is
hyperbolic and has unstable dimension $u$, then the induced toral
automorphism $a_A\colon\T^n\to\T^n$ has entropy~\cite{Bowen1971}
\[
  \htop(a_A)=\log\spr(\Lambda^u A).
\]
Fix the Kummer K3 surface $X$.
For $A\in\SL(4,\Z)$, we write $F_A$ for
the distinguished Farb--Looijenga representative and
$\mathcal{FL}_A$ for its isotopy class.  We recall the construction in
Section~\ref{subsec:FLconst}. The classes satisfy
$\mathcal{FL}_{AB}=\mathcal{FL}_A\mathcal{FL}_B$~\cite[Remark~2.3]{FarbLooijenga2025}. Throughout, we also use a matrix to denote the map it induces on the torus. 

The two entropies of interest are
\begin{align}
 \htop(F_A)&=\htop(A)=\sum_{|\lambda|>1}\log|\lambda|,
 \label{eq:two-scales-toral}
 \end{align}
 
 and
 \begin{align}
 \hhom(F_A)&=\log\max\{1,\spr(\Lambda^2A)\}.
 \label{eq:two-scales-k3}
\end{align}
The second identity follows from the decomposition of $H_2$ into
six toral classes and sixteen exceptional classes; the action on
the latter has finite order~\cite[Theorem~1.1, Proposition~2.5, and Corollary~2.6]{FarbLooijenga2025}.

Write $E_{ij}(a)$ for the $4\times 4$ elementary shear obtained from the
identity matrix by putting $a$ in its $(i,j)$-entry, where $i\ne j$.  
 Borrowing language from Fried \cite{Fried1982}, we define a \emph{isentropic even-shear factorization} of a hyperbolic
matrix $B\in\SL(4,\Z)$ (of unstable dimension $u$) to be a factorization
\[
 B=\gamma_N\cdots\gamma_1,\qquad
 \gamma_\nu=E_{i_\nu j_\nu}(2r_\nu),\quad r_\nu\in\Z,
\]
for which
\begin{equation}\label{eq:intro-word}
 \spr\bigl(|\Lambda^p\gamma_N|\cdots|\Lambda^p\gamma_1|\bigr)
 \le\spr(\Lambda^uB),\qquad 0\le p\le4.
\end{equation}

Our first result finds Smale representatives in
Farb--Looijenga isotopy classes associated to matrices admitting an
isentropic even-shear factorization.

\Needspace{10\baselineskip}
\begin{theorem}
\label{thm:mainrealization}
Let $A\in\SL(4,\Z)$ be hyperbolic and satisfy $A\equiv I\pmod2$.
Suppose that $A$ is conjugate over $\Q$ to a matrix
$B\in\SL(4,\Z)$ admitting an isentropic even-shear factorization. Then
$\mathcal{FL}_A$ contains a Smale diffeomorphism
$g_A\colon X\to X$ with
\[
 \htop(g_A)=\htop(F_A).
\]
\end{theorem}

For example, consider the family
\begin{equation}\label{eq:Pn}
 P_n=E_{32}(2)E_{43}(2)E_{14}(2)E_{21}(2n)
 =\begin{pmatrix}1&0&0&2\\2n&1&0&0\\4n&2&1&0\\0&0&2&1\end{pmatrix}.
\end{equation} whose corresponding mapping classes $\mathcal{FL}_{P_n}$ are pairwise distinct by Corollary~\ref{cor:Pn-distinct}. 

For every integer $n\ge1$, the matrix $P_n$ is hyperbolic, is congruent to $I$ modulo $2$, and has the displayed isentropic even-shear factorization; see Proposition~\ref{prop:Pn-family}.
Thus applying Theorem~\ref{thm:mainrealization} shows that $\mathcal{FL}_{P_n}$ has a Smale representative of entropy $\htop(F_{P_n})$.
Other explicit examples are given in Appendix~\ref{app:explicit-examples}.

\subsection{Entropy reduction on K3}
The next result shows that the homological entropy can be ``asymptotically realized''
by taking high enough powers.

\begin{theorem}\label{thm:main}
Let $A\in\SL(4,\Z)$ satisfy $A\equiv I\pmod2$.
For every $\varepsilon>0$ there is $k_0=k_0(A,\varepsilon)$ such that, for every integer $k\ge k_0$, the class $\mathcal{FL}_{A^k}$
contains a Smale diffeomorphism $g_k$ satisfying
\begin{equation}\label{eq:main}
\hhom(F_A)\le\frac1k\htop(g_k)\le\hhom(F_A)+\varepsilon.
\end{equation}
In particular, for any $A\in \mathrm{SL}(4,\Z)$ that is hyperbolic with exactly one or three expanding eigenvalues, there exists a power $A^k$ and a Smale representative $g_k\in \mathcal{FL}_{A^k}$ with
\[
 \htop(g_k)<\htop(F_{A^k}).
\]
\end{theorem}

For the explicit
family $P_n$, whose entropy has asymptotic growth $\htop(F_{P_n})=\log n+O(1)$ and
$\hhom(F_{P_n})=\frac23\log n+O(1)$ (see
Proposition~\ref{prop:Pn-family}), Proposition~\ref{prop:Pn-quantitative} gives the
additional uniform estimate
\[
 \frac1k\htop(g_{n,k})
 \le\left(1-\frac{\lfloor k/3\rfloor}{k}\right)\log(n+1)+\log K,
 \qquad [g_{n,k}]=\mathcal{FL}_{P_n^k},
\]
where $K$ is independent of $n,k\ge1$. Thus, for every fixed
$k\ge3$, these classes admit strict entropy reduction from the examples in \cite{FarbLooijenga2025} for sufficiently large $n$.

Farb and Looijenga conjecture that if $A$ has exactly three expanding
eigenvalues, then every smooth $g\in\mathcal{FL}_A$ satisfies
$\htop(g)>\hhom(F_A)$~\cite[Conjecture~1.3, p.~3]{FarbLooijenga2025}.
Writing these eigenvalues as $\lambda_1,\lambda_2,\lambda_3$, with
$|\lambda_1|\ge|\lambda_2|\ge|\lambda_3|>1$, they further suggest that
the gap at the minimum should be close to, or equal to,
$\log|\lambda_3|$. This is the gap for their representative $F_A$.

Theorem~\ref{thm:main} rules out this proposed value of the gap for
sufficiently high powers. In fact, for $A\equiv I\pmod2$,
\[
 \lim_{k\to\infty}\frac1k
 \left(\inf_{g\in\mathcal{FL}_{A^k}}\htop(g)
                  -\hhom(F_{A^k})\right)=0,
\]
whereas $\htop(F_{A^k})-\hhom(F_{A^k})=k\log|\lambda_3|$.
The isotopy class varies with $k$; this leaves open whether a fixed
class has a positive gap above homological entropy, or whether that
bound can be approached or attained within the class.

The proof combines an area bound for geometric intersections with
the fitting theorem of Shub and Sullivan~\cite[Theorem~1.1]{ShubSullivan1975}. The first step belongs to
the circle of ideas developed by Gromov~\cite[\S2]{Gromov1987}, Arnold~\cite{Arnold1990a,Arnold1990b}, Shub~\cite[\S V]{Shub}, and
\c{C}ineli--Ginzburg--G\"urel~\cite[Lemma~5.3]{CGG2024}: area growth controls an average of
intersection counts. The second step produces a fitted representative
whose entropy is determined by the intersections of image cores
with cocores.

\subsection{Axiom A nonattainment of the homological bound}
%One might next ask whether the \emph{homological} entropy of the class
%$\mathcal{FL}_{P_n}$ can be exactly attained. The answer  is ``no'' for Axiom A diffeomorphisms in some mapping classes.
Our next result shows that the equality $\hhom(f) = \htop(f)$ cannot always be attained by an Axiom A diffeomorphism  $f$ (let alone a structurally stable one). Examples exist in the same family $P_n$ discussed above.

\begin{theorem}
\label{thm:axiomAobstruction}
Let $\ell$ be a prime number satisfying
\[
 \ell\equiv1\pmod{33}.
\]
If $f\in \mathcal{FL}_{P_\ell}$ is Axiom~A, then
\[\htop(f) > \hhom(f).\]
\end{theorem}
The same conclusion holds for the powers 
$\mathcal{FL}_{P_\ell^k}$.
The proof uses the Lefschetz zeta function to give an algebraic constraint. The same ideas appeared earlier in work of Fried \cite[\S1]{Fried1980}, who used Lefschetz zeta functions to exhibit toral homotopy
classes in which no Axiom~A representative attains the minimum
entropy.

\subsection{Proof strategy and overview}
\label{subsec:geometric-picture}
For an orientation-preserving diffeomorphism of the smooth Kummer variety $X$, the induced action on the homology can be non-trivial only in the second homology. For $A\equiv I\pmod2$, the action by $F_A$, given by~\cite[Proposition~2.5]{FarbLooijenga2025}, is
\[
 (F_A)_{*2}\cong\Lambda^2A\oplus I_{16}
 \qquad\text{over }\Q.
\]
The distinguished Farb-Looijenga diffeomorphism $F_A$ nevertheless retains the entropy of the whole toral map. 

The existence of Smale representatives in smooth isotopy classes goes back to work of Smale,
Shub, and Williams in the early 1970s: every diffeomorphism of a closed manifold is smoothly
isotopic to a Smale diffeomorphism. Shub and Sullivan developed this construction using handle
decompositions, relating the resulting dynamics to the topology of the manifold~\cite[pp.~110,
114]{ShubSullivan1975}. For our purposes, a particularly useful feature of their construction
is that it also allows us to compute the entropy.

The construction, called \emph{fitting}, arranges the dynamics relative to a handle decomposition.
Under the hypotheses recalled in Section~\ref{sec:preliminaries}, it preserves the geometric
intersection matrices that count intersections of image cores with cocores; these matrices
then describe the symbolic dynamics of the resulting Smale diffeomorphism. Its entropy is the
logarithm of their largest spectral radius~\cite[Theorem~1.1 and pp.~117--118]{ShubSullivan1975}.
To control entropy, we therefore seek a representative and a handle decomposition for which
these geometric intersection counts have the desired growth.

We therefore get three different growth rates:
\begin{center}
\small
\begin{tabular}{@{}lll@{}}
\toprule
Source of growth & Matrix & Entropy\\
\midrule
Hyperbolic toral map & $\Lambda^u A$ & $h_{top}(F_A)$\\
Kummer homology & $\Lambda^2 A\oplus I_{16}$ & $\hhom(F_A)$\\
Fitted symbolic dynamics & $G_p\ge0$ & $\log\max\{1,\max_p\spr(G_p)\}$\\
\bottomrule
\end{tabular}
\end{center}
Here $u$ is the unstable dimension. 

Proofs of both Theorems \ref{thm:mainrealization} and \ref{thm:main} apply the Shub-Sullivan fitting to modified Farb-Looijenga diffeomorphisms, using different handle decompositions to get different geometric crossings, which gives the desired topological entropy.

\medskip
\noindent\textbf{Realization.}
For Theorem~\ref{thm:mainrealization}, we begin on the torus.
Following Fried \cite[Lemmas~3--4 and p.~180]{Fried1982}, we first replace the elementary
shears by equivariant maps with complete product crossings. Their geometric matrices multiply
under composition, and the isentropic factorization condition bounds their growth by the toral
entropy. The standard handle decomposition on the torus induces a handle decomposition on $X$ by projecting and adding a 2-handle for each singularity. We then arrange  that
the resolved map preserves the resulting filtration. Finally, applying the Shub-Sullivan fitting,
we get an Axiom A representative with the same topological entropy as the homological entropy
on the torus. The proof is carried out in Section~\ref{sec:realization}, including verifying
the $P_n$ examples; Appendix~\ref{app:explicit-examples} gives some more explicit examples.

\medskip
\noindent\textbf{Reduction.}
Section~\ref{sec:lowering} proves Theorem~\ref{thm:main}. We work directly with a ({\em special}) handle presentation of $X$ with only 0-, 2-, and 4-handles. We choose suitable representatives that preserve its filtration. To apply Shub-Sullivan fitting to reduce entropy, we need to bound the geometric intersections between images of cores and cocores.
The bound comes from averaging over small perturbations of the cocores. A Crofton inequality of Arnold~\cite{Arnold1990a,Arnold1990b} (see also \cite[Lemma~5.3]{CGG2024}) bounds the average number of intersections by the areas of the image cores, and hence bounds the entropy of one fitted representative by its maximal area expansion of $A^k$, which we show to be of the same growth as $e^{k\cdot\hhom(F_A)}$. 

\medskip
\noindent\textbf{Nonattainment.}
In Section~\ref{sec:nonattainment}, we prove Theorem~\ref{thm:axiomAobstruction}, which uses
a different feature of finite symbolic dynamics. If a real signed matrix has an eigenvalue
$\mu$ whose modulus equals the spectral radius of a dominating nonnegative matrix, the phase
$\mu/|\mu|$ is a root of unity by \cite{Wielandt1950}. For an Axiom~A map $f$, a signed symbolic
factorization of the Lefschetz zeta function imposes the same restriction on its zeros and
poles on the circle $|t|=e^{-\htop(f)}$~\cite[cf.\ \S1]{Fried1980}. On $X$, odd homology vanishes,
so reciprocals of homological eigenvalues are poles.
The arithmetic calculation for $P_\ell$ as in Theorem \ref{thm:axiomAobstruction} produces an eigenvalue $|\mu|=e^{\hhom(f)}$ whose phase is not a root of unity, and gives the obstruction in every positive power.

\subsection{Further discussion}
\label{sec:questions}
There are quite a few open directions to explore in this circle of questions. Here are a few of the more immediate ones.
 Theorem~\ref{thm:main} concerns entropy normalized over powers.
For a fixed mapping class $\mathcal{FL}_A$, it remains open whether
\[
 \inf\{\htop(f):f\in\operatorname{Diff}^{\infty}(X),\
                    [f]=\mathcal{FL}_A\}=\hhom(F_A)
\]
 and, when equality holds, whether the
infimum is attained. Theorem~\ref{thm:axiomAobstruction} only rules out Axiom~A diffeomorphisms attaining the homological entropy in the specified arithmetic classes.  It would be interesting to find obstructions to realization by arbitrary diffeomorphisms. The assumption that $A\equiv I\pmod2$ in the arguments here is essentially a simplifying assumption, but we have not checked whether it can be removed from the main results here.

 We have written two companion papers \cite{WangWilkinsonSmaleFitting, WangWilkinsonRationalSurfaces} to this one, in which we study related questions on other closed, simply connected manifolds.
 In  \cite{WangWilkinsonSmaleFitting}, we consider manifolds of dimension at least $6$, where the arguments turn out to be quite a bit simpler. 
 In \cite{WangWilkinsonRationalSurfaces}, we consider another class of projective algebraic varieties in dimension 4 -- the $n$-point blowups of $\CC{\mathbb P}^2$ -- and construct Smale entropy-minimizers using techniques from $4$-manifold topology.

\section*{Acknowledgement} We thank Benson Farb for bringing this interesting question to our attention and for many illuminating conversations on the subject.

\section*{AI Disclosure}
Generative AI was used in the development of this paper.  We view its role in this work as that of a  collaborator, and as with human collaborators, it is difficult and not necessarily desirable to attribute specific  ideas to individual contributors. However, we recognize a need in this transitional period to attempt such an accounting, and here is our best effort at it.

A chatbot assisted with literature searches, helped implement the details of many ideas proposed by the authors, including carrying out extensive computations arising from these ideas. Primarily these contributions took place during  early summer of 2026. A September model also made a substantial contribution by suggesting the use of an averaged intersection estimate (given in Lemma ~\ref{prop:incidence}) in the proof of Theorem~\ref{thm:main}.

The authors have written the paper, partly based on preliminary AI-generated notes, and take full responsibility for its final content, including both mathematical arguments and historical background.
\section{Preliminaries}
\label{sec:preliminaries}

\subsection{Handle decompositions and intersection matrices}
\label{subsec:classical-fitting}
Let $M$ be an $m$-dimensional manifold. For $0\le p\le m$, an \emph{$p$-handle} is an embedded copy $H_j$ of
$D^p\times D^{m-p}$. Its boundary has two parts
\[
 \partial_-H_j=\partial D^p\times D^{m-p},\qquad
 \partial_+H_j=D^p\times\partial D^{m-p}.
\]
To attach $H_j$ to a manifold with boundary, one identifies the attaching region $\partial_-H_j$ with a smooth embedding of $\partial D^p\times D^{m-p}$ in the boundary and rounds the resulting corners. The two disks
\[
 D_j=D^p\times\{0\},\qquad L_j=\{0\}\times D^{m-p}
\]
are the \emph{core} and \emph{cocore} of $H_j$. Their boundaries are called the attaching sphere and the belt sphere, respectively. A zero-handle is an $m$-disk with empty attaching boundary.

A \emph{handle decomposition} of a closed smooth
$m$-manifold $M$ is a finite collection of such handles, attached in increasing order of index. Write
\[
 \varnothing=M_{-1}\subset M_0\subset\cdots\subset M_m=M,
\]
where $M_p$ is obtained from $M_{p-1}$ by attaching index $p$ handles along disjoint embeddings into $\partial M_{p-1}$, with $M_p=M_{p-1}$ if there are no $p$-handles. The product coordinates (before rounding corners) on the handles, including their attaching maps, are part of the decomposition. 

A diffeomorphism $f$ \emph{preserves the handle filtration} if
\begin{equation}\label{eq:prelim-filtration}
 f(M_p)\subset\Int M_p\qquad\forall 0\le p<m.
\end{equation}
Suppose the images $f(D_j)$ of the index $p$ cores are transverse to the index $p$ cocores $L_i$. Define the geometric intersection matrix by 
\[
 G_p(f)_{ij}:=\#\bigl(f(D_j)\cap L_i\bigr),
 \qquad \operatorname{index}(H_i)=\operatorname{index}(H_j)=p.
\]
Orienting the cores and counting with signs instead gives a matrix on $H_p(M_p,M_{p-1};\Z)$. These matrices form the induced map of the handle chain complex and hence induce $f_*$ on homology.

\subsection{Fitted handles and the fitting theorem}
Given a handle decomposition with handles $H_j=D^p\times D^{m-p}$, we call $D^p\times\{y\}$ the \emph{core disks} and  $\{x\}\times D^{m-p}$ the \emph{cocore disks}, which are disks parallel to the core and cocore.

Following Shub--Sullivan \cite[Definition~1.2]{ShubSullivan1975}, a handle decomposition is \emph{fitted} if a core disk that meets a core disk of smaller dimension contains that entire disk.

\begin{figure}
    \centering
    \includegraphics[width=0.9\linewidth]{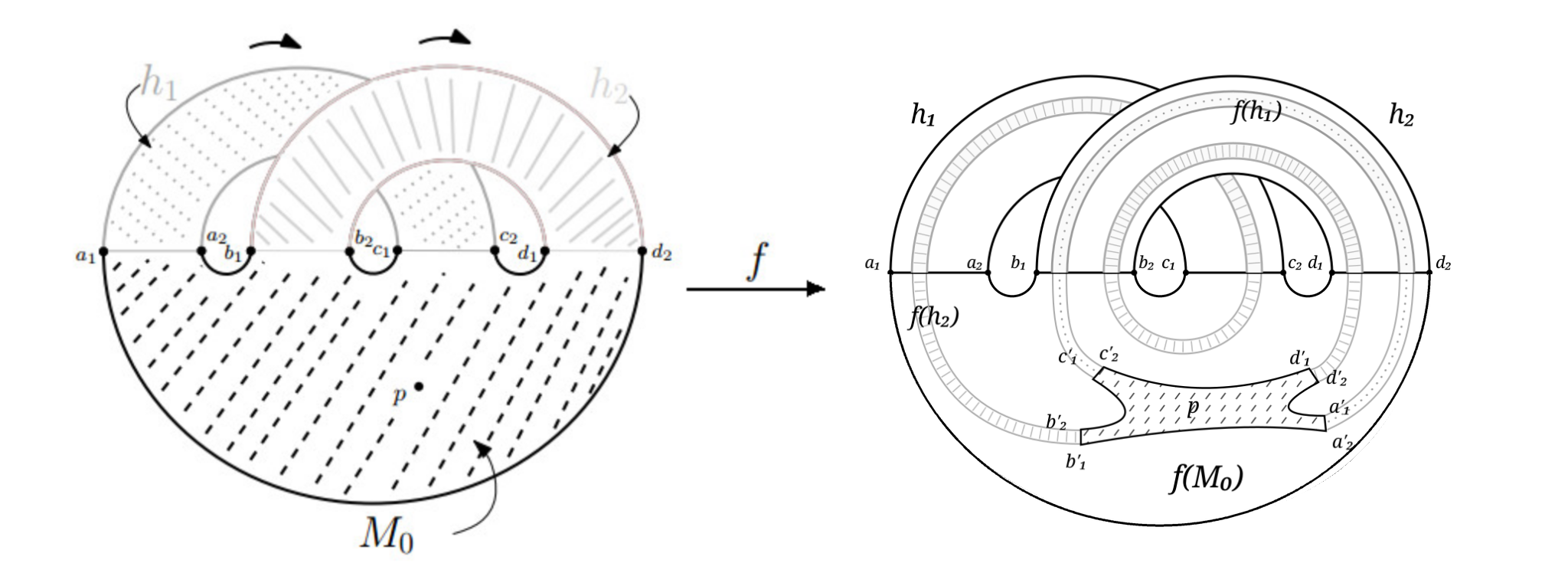}
    \caption{A Fitted diffeomorphism, adapted from  \cite[Figure 6]{deRezendeVillapouca2017}}
    \label{fig:fitted}
\end{figure}

For a fitted decomposition, a filtration-preserving diffeomorphism $f$ is called \emph{fitted} if, for every pair of core disks $C,C'$,
\[
 f(C)\cap C'\ne\varnothing\quad\Longrightarrow\quad C'\subset f(C).
\] See Figure \ref{fig:fitted} for an illustration of a fitted diffeomorphism.

Shub--Sullivan showed that any diffeomorphism that preserves a handle filtration can be isotoped (along with the handles) to be an Axiom A and structurally stable fitted diffeomorphism, while preserving the same geometric intersection matrix. 

\Needspace{12\baselineskip}
\begin{theorem}[Shub--Sullivan fitting {\cite[Theorem~1.1, Proposition~1.3]{ShubSullivan1975}}]\label{thm:SS-fitting}
Suppose $f$ preserves a handle filtration and its image cores are transverse to the cocores of the same index. The handle decomposition can be isotoped to be fitted and $f$ can be smoothly isotoped to an Axiom A structurally stable fitted Smale diffeomorphism $g$ with $ G_p(g)=G_p(f)\qquad\text{for every }p$, and
\begin{equation}\label{eq:prelim-fitted-entropy}
 \htop(g)=\log\max\{1,\max_p\spr(G_p(g))\}.
\end{equation}
\end{theorem}

In fact, each basic set of $g$ is topologically conjugate to the subshift of finite type associated to an irreducible recurrent block of the corresponding geometric intersection matrix.

\subsection{Construction of the Farb--Looijenga diffeomorphism}\label{subsec:FLconst}
We recall from \cite{FarbLooijenga2025} how real oriented blowup and Hopf collapse on $\T^4$, followed by quotient by the lifted involution, give rise to the smooth Kummer surface $X$ and how toral automorphisms are adjusted near the blowup to define diffeomorphisms of $X$. This construction will also be used in Sections~\ref{sec:resolution} and~\ref{subsec:general-cutoff}.

\smallskip
\noindent\textbf{The quotient and its resolution.}
Write $\T^4:=\R^4/\Z^4$. We equip $\R^4$ with a complex structure compatible with its orientation, so that $\R^4\cong\CC^2$, and let
\[
 \iota(x):=-x,\qquad
 \mathcal P:=\operatorname{Fix}(\iota)
 =\T^4[2]=\tfrac12\Z^4/\Z^4.
\]
Then $\mathcal P$ consists of the sixteen fixed points. The quotient $\T^4/\langle\iota\rangle$ is a smooth manifold away from images of $\mathcal P$. Near the image of each $p\in\mathcal P$, it is locally modeled by the neighborhood of $0$ in $\CC^2/\{\pm1\}$.

To resolve this singularity, first blow up the origin in $\CC^2$, replacing $0$ by $\{0\}\times \CP^1$ via \[
 \{(z,\ell)\in\CC^2\times\CP^1:z\in\ell\},
 \qquad (z,\ell)\longmapsto z.
\] 
The blow up can be covered by coordinate charts $z=(u,uw)$ and $z=(u'v,u')$; with $\{0\}\times \CP^1$ covered by $u=0$ and $u'=0$. The involution lifts to $(z,\ell)\mapsto(-z,\ell)$ and its quotient is smooth, with coordinates
\begin{equation}\label{eq:kummer-resolution-charts}
 (\rho,w):=(u^2,w),\qquad
 (\rho',v):=((u')^2,v),\qquad
 \rho'=\rho w^2,\quad v=w^{-1}.
\end{equation}
This shows that the quotient is the complex line bundle $\cO_{\CP^1}(-2)$, with its zero section a sphere of self-intersection $-2$.

Performing this construction at all sixteen points gives the \emph{Kummer resolution}
\[
 \pi\colon X\longrightarrow\T^4/\langle\iota\rangle.
\]
The surface $X$ is a K3 surface. We call $E_p:=\pi^{-1}([p])$ the \emph{exceptional sphere}
over $p$, and $[E_p]\in H_2(X;\Z)$ its \emph{exceptional class}. A closed tubular neighborhood
$N_p$ of $E_p$ is a disk bundle in $\cO_{\CP^1}(-2)$, with boundary $S^3/\{\pm1\}\cong\mathbb{RP}^3$. Outside these neighborhoods, $X$ is identified with the
corresponding part of the torus quotient. We fix this construction and its identification with
$X$ throughout. See~\cite[\S2.1]{FarbLooijenga2025}.

\smallskip
\noindent\textbf{Extending maps across the exceptional spheres.}
A diffeomorphism $g$ of the torus is \emph{$\iota$-equivariant} if $g\iota=\iota g$; an \emph{equivariant isotopy} is an isotopy $g_s$ for which this identity holds for every $s$. Such a map descends to the quotient, and the permutation it induces on $\mathcal P$ is constant along an equivariant isotopy. For the linear map $A$, this permutation is its action modulo two; in particular, $A\equiv I\pmod2$ means that every point of $\mathcal P$ is fixed.

 Suppose that $g$ is $\iota$-equivariant, and in centered coordinates near each $p\in\mathcal P$,
\[
 g(p+z)=g(p)+C_pz,\qquad C_p\in\mathrm{GL}(2,\CC).
\]
Then $(z,\ell)\mapsto(C_pz,C_p\ell)$ defines a smooth map between the blowups at $p$ and $g(p)$ and descends smoothly in the coordinates~\eqref{eq:kummer-resolution-charts}. In this case, we say that a toral map \emph{descends and resolves}.
Starting with a holomorphic automorphism fixing the origin of the complex $2$-torus $(\CC/(\Z+i\Z))^2\cong\T^4$, this procedure gives the classical construction of Kummer automorphisms. Such an automorphism is induced by a complex-linear map preserving the lattice, and so commutes with $\iota$; see McMullen~\cite[\S4]{McMullen2002} for further discussion of the construction and its dynamics.

A general real matrix need not preserve complex lines, so in general, it does not descend and resolve. Farb and Looijenga overcome this obstruction using a path connecting its action on real directions to a complex-linear
action before performing the resolution~\cite[\S2.3, pp.~5--8]{FarbLooijenga2025}.
We describe this construction in the case when $g$ is the linear map $a_A\colon \T^4\to \T^4$
induced by $A\in\operatorname{SL}(4,\Z)$.

Their construction begins with the \emph{real oriented blowup}: at each $p$, replace a small neighborhood of $p$ by the product $[0,\epsilon]\times S^3$ via
\[
 [0,\epsilon]\times S^3\to T^4:  (r,u)\longmapsto p+ru.
\]
This replaced $\T^4$ by a manifold $Y$ diffeomorphic to removing 16 neighborhoods around the fixed points in $\T^4$, which $16$ boundary compoenents, each diffeomorphic to $S^3$. The lifted toral automorphism extends naturally to $Y$, sending the ray $u$ over $p$ to $Au/\|Au\|$.

One can also attach an \emph{external collar} $\partial Y\times[0,1]$ by identifying $(y,0)$ with $y\in\partial Y$, and the resulting manifold is still diffeomorphic to $Y$. Then, using the \emph{Hopf fibration} $S^3\to\CP^1: u\mapsto\CC u$, we collapse each boundary component to a copy of $\CP^1$. Taking the quotient by the lifted involution gives a smooth manifold diffeomorphic to $X$.

\begin{figure}
    \centering
    \includegraphics[width=0.5\linewidth]{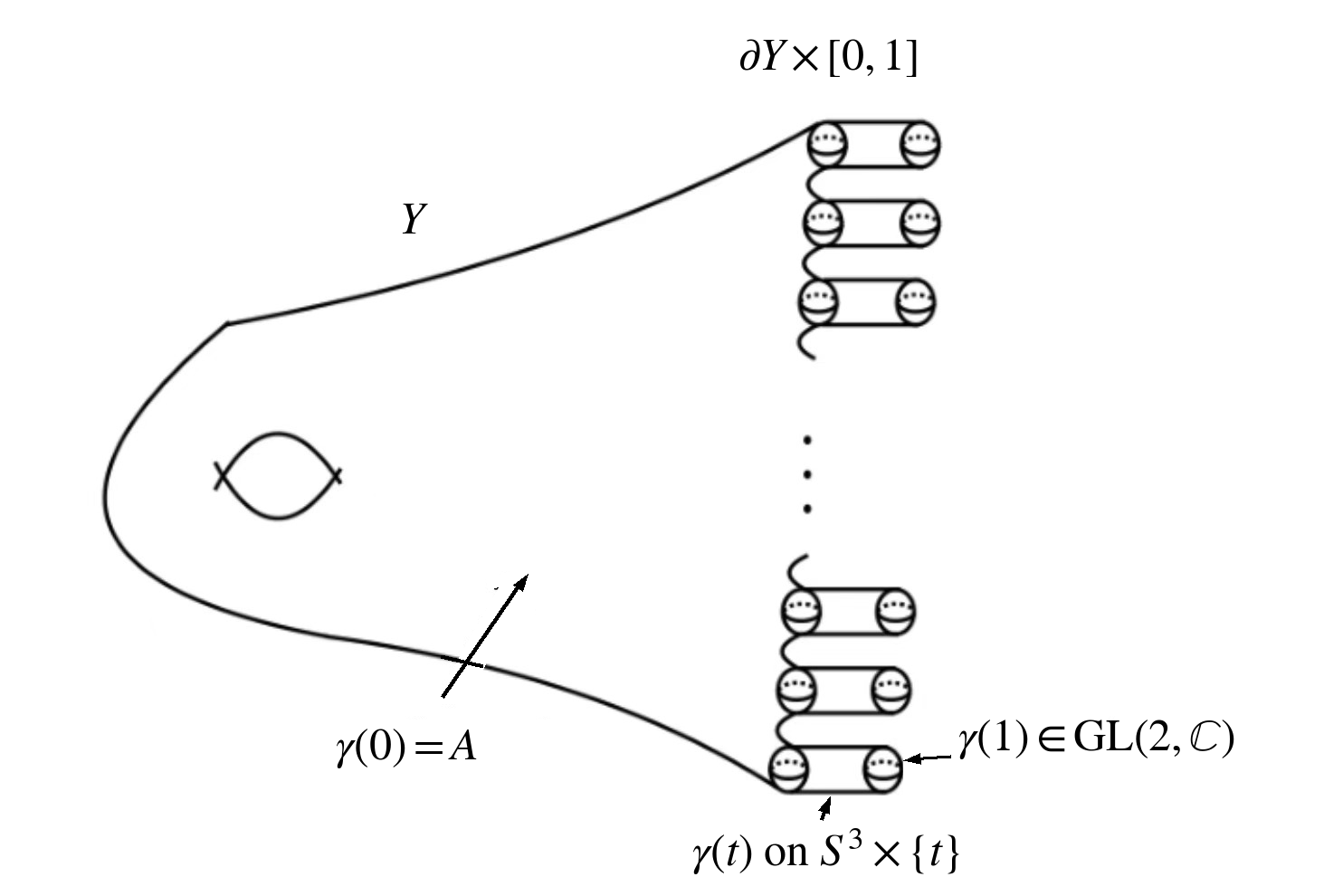}
    \caption{The Farb-Looijenga diffeomorphism before quotient. Adapted from \cite[Figure 3]{FarbLooijenga2025}.}
    \label{fig:kumfA}
\end{figure}

Farb and Looijenga use the external collars on the sixteen boundary spheres to carry a smooth path $\gamma\colon [0,1]\to\mathrm{GL}^+(4,\R)$ with $\gamma(0)=A$ and $\gamma(1)\in \mathrm{GL}_2\CC$
constant near its endpoints. The path gives a diffeomorphisms of the external collars:
\[
 (p,u,t)\longmapsto\left(Ap,\frac{\gamma(t)u}{\|\gamma(t)u\|},t\right), \qquad (p,u,t)\in \partial Y\times[0,1]
\]
See Figure~\ref{fig:kumfA}. At the new boundary $\partial Y\times{1}$, the diffeomorphism respects the fibers of
the \emph{Hopf fibration} $S^3\to\CP^1$ and descends to a diffeomorphism on the union of $\CP^1$s. Taking the quotient by the lifted involution gives a smooth diffeomorphism of $X$.

We denote their representative by $F_A$. Their entropy calculation gives $\htop(F_A)=\htop(a_A)$~\cite[Theorem~1.1 and \S3.2]{FarbLooijenga2025}.

\smallskip
\noindent\textbf{The isotopy class.}
 The following fact explains why the path chosen in the construction does not change the smooth isotopy class. Therefore, for constructions in the rest of the paper, we shall always use a path with $\gamma(1)=id$ for simplicity.

\begin{lemma}[{\cite[Lemma~2.2, Remark~2.3]{FarbLooijenga2025}}]\label{lem:kummer-collar-path}
Fix $A\in\mathrm{GL}^+(4,\R)$ and an orientation-compatible complex structure on $\R^4$. Any two paths from $A$ to $\mathrm{GL}(2,\CC)$ are homotopic through such paths, keeping the endpoint $A$ fixed and allowing the other endpoint to move in $\mathrm{GL}(2,\CC)$.
\end{lemma}
\begin{proof}
The inclusion $\mathrm{GL}(2,\CC)\subset\mathrm{GL}^+(4,\R)$ induces a surjection on fundamental
groups. To see this, retract the two groups onto $\mathrm U(2)$ and $\mathrm{SO}(4)$:
the loop $\operatorname{diag}(e^{2\pi it},1)$ generates $\pi_1(\mathrm U(2))\cong\Z$, and its
image is a full rotation in a real $2$-plane, representing the nontrivial element of
$\pi_1(\mathrm{SO}(4))\cong\Z/2$. Since $\mathrm{GL}(2,\CC)$ is connected, the difference
between two paths can thus be absorbed by moving their complex-linear endpoints.
\end{proof}

A homotopy of these paths gives a smooth isotopy of the resolved maps. The class $\mathcal{FL}_A$ is therefore independent of these choices, and satisfies $\mathcal{FL}_{AB}=\mathcal{FL}_A\mathcal{FL}_B$.

Finally, we use this description to describe the homology action of $\mathcal{FL}_A$. The exceptional classes span a $16$-dimensional subspace. Its orthogonal complement for the intersection form is identified over $\Q$ with $H_2(\T^4;\Q)\cong\Lambda^2\Q^4$; we call its elements \emph{toral classes}. 

We have 
\[
 H_2(X;\Q)\cong\Lambda^2\Q^4\oplus\bigoplus_{p\in\mathcal P}\Q[E_p],
 \qquad (F_A)_{*2}\cong\Lambda^2 A\oplus\Pi_A,
\]
where $\Pi_A[E_p]:=[E_{Ap}]$, see~\cite[Proposition~2.5]{FarbLooijenga2025} The permutation matrix $\Pi_A$ has finite order, and equals $I_{16}$ when $A\equiv I\pmod2$. This gives the homological entropy formula~\eqref{eq:two-scales-k3}.

\section{Realizing the toral entropy}
\label{sec:realization}
We choose a product handle decomposition of the torus so each of the 16 fixed points of the
involution lies in a zero-handle. We isotope the elementary shears so that they preserve this
filtration, with prescribed geometric intersections between cores and cocores, and complex-linear
contractions in the zero-handles. We then descend the handle-decomposition to the Kummer surface,
descending the other handles to the quotient, and replacing each zero-handle by a zero-handle
and a two-handle. Finally, we apply Shub--Sullivan fitting Theorem to the descended diffeomorphism
on K3. 

\subsection{Torus handles and geometric intersections}
\label{subsec:fried-criterion}
\label{sec:equivariant-proof}
On each circle $\R/\Z$, take the two intervals of radius $0<\eta<1/8$ centered at $0$ and $1/2$ as zero-handles, and the closures of the two complementary intervals as one-handles. Their products give handles $H_j$ of $\T^4$ with index being the number of one handles in the product.
After adjusting attaching collars and rounding corners, we take the handle filtration
\begin{equation}\label{eq:torus-handles}
 M_p=\bigcup_{\operatorname{index}(H_j)\le p}H_j,
 \qquad 0\le p\le4.
\end{equation}
The numbers of handles are $(16,64,96,64,16)$.
Each point of $\mathcal P=\operatorname{Fix}(\iota)$ is the center of a zero-handle.
The involution $\iota$ preserves each zero-handle and exchanges pairs of all positive-index handles.

We denote the core of $H_j$ by $D_j$ and the cocore by $L_j$. For each $D_j$, let $V_j$ be the coordinate plane spanned by the directions of $D_j$.
We index exterior-power matrices by these coordinate planes.

\begin{figure}[!htb]
\centering
\includegraphics[scale=.32]{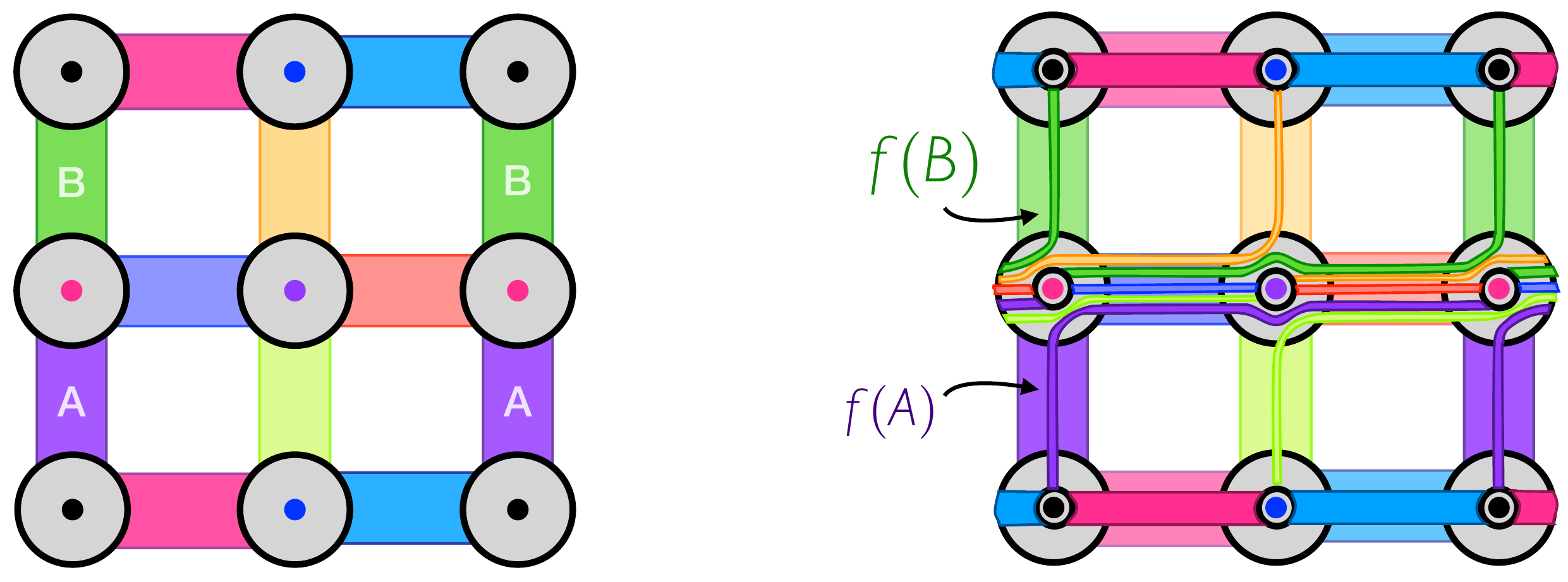}
\caption{The equivariant modification of $E_{12}(2)$. Each half of the vertical generator acquires one horizontal circuit.
The involution exchanges the halves. Coincident colored paths are separated into parallel strips when thickened.}
\label{f=fitting}
\end{figure}

We first show that the matrix $B$ can be isotoped to a smooth diffeomorphism $f$ on the torus, which is fitted to this handle decomposition, and acts by complex linear contraction in the zero-handles. Figure~\ref{f=fitting} gives an illustration of the handles and the fitting in dimension $2$.

\Needspace{12\baselineskip}

\begin{proposition}
\label{thm:equivariant-word}
Let $B=\gamma_k\cdots\gamma_1$, $k\ge1$, be a product of even elementary shears. There is a smooth diffeomorphism $f$ of $\T^4$, $\iota$-equivariantly isotopic to $B$, preserving the filtration \eqref{eq:torus-handles}.
In each zero-handle, in centered complex coordinates,
\begin{equation}\label{eq:origin-germ}
 f(z_1,z_2)=(\alpha z_1,\beta z_2),\qquad 0<\alpha<\beta<1.
\end{equation}
For $0\le p\le4$, every coordinate $p$-plane $W$, and every index $p$ core $D_j$,
\begin{equation}\label{eq:word-exact-matrices}
 \sum_{i:\,V_i=W}\#\bigl(f(D_j)\cap L_i\bigr)
 =\bigl(|\Lambda^p\gamma_k|\cdots
             |\Lambda^p\gamma_1|\bigr)_{W,V_j}.
\end{equation}

Write $w=(\gamma_k,\ldots,\gamma_1)$ and
$G_p(w):=|\Lambda^p\gamma_k|\cdots|\Lambda^p\gamma_1|.$
Then 
\begin{equation}\label{eq:spetralagree}
    \spr G_p(f)=\spr G_p(w)
\end{equation} for every $0\le p\le 4$.
\end{proposition}

 Note that the matrix $G_p(w)$ need not be equal to $|\Lambda^pB|$.

\begin{proof}
Consider first a shear $\gamma=E_{ab}(2r)$ with the $a$-coordinate drawn horizontally and the $b$-coordinate drawn vertically. We isotope the shear to be a fitted map as follows. 

Each zero handle is mapped into itself via
\[
 (z_1,z_2)\longmapsto
 (\alpha^{1/k}z_1,\beta^{1/k}z_2).
\]

Each horizontal one-handle is mapped to a thinner strip inside the one-handle. Each vertical
one-handle is mapped to a long, thin strip making one vertical passage and $|r|$ horizontal
circuits with orientation given by $\mathrm{sign}(r)$. Arrange the circuits along the two
horizontal one-handles with $b$-coordinate $0$, and join the ends to the corresponding images
of the contracted zero-handles. Make these choices in pairs exchanged by $\iota$.
Figure~\ref{f=fitting} illustrates the construction for $r=1$. All other one handles are mapped
into thinner strips inside themselves.

Extend the construction over $2$ handles in the $a,b$-direction as in
Fried~\cite[Lemma~4]{Fried1982} and Figure~\ref{f=fitting}. In the remaining coordinates, take products with odd circle diffeomorphisms that contract each zero-handle into itself maps the one-handle into itself and the attached zero-handles. Choose their linear contractions, and those in the $a,b$-plane, to agree with the prescribed zero-handle maps.The product map becomes a fitted diffeomorphism isotopic to $\gamma$ that commutes with $\iota$.

We now count the intersections for one shear. For each pair of individual index $p$ handles,
the counts are as follows. The image $f(D_j)$ meets $L_j$ once. If the $b$-coordinate is a
core direction of $H_j$ and the $a$-coordinate is not, then $f(D_j)$ also meets the cocore of
each of two handles $|r|$ times: these handles are obtained from $H_j$ by replacing its
$b$-coordinate one-handle by the zero-handle centered at $0$, and its $a$-coordinate zero-handle
by either of the two one-handles, leaving all other factors unchanged. All other intersections
are empty.

Grouping these individual counts by the target coordinate plane gives a diagonal coefficient $1$, an off-diagonal coefficient $2|r|$ when the $b$-direction is replaced by the $a$-direction, and zero otherwise. Thus
\[
 \sum_{i:\,V_i=W}\#\bigl(f(D_j)\cap L_i\bigr)
 =\bigl(|\Lambda^p\gamma|\bigr)_{W,V_j}.
\]

Now compose the representatives in the order $\gamma_k\cdots\gamma_1$. Each component passing through an intermediate handle is a whole parallel core disk. Its image under the next representative therefore contributes exactly the elementary counts just computed.
Summing over the intermediate handles gives ordinary matrix multiplication. Since the grouped counts depend only on the core directions, their product is
\[
 |\Lambda^p\gamma_k|\cdots|\Lambda^p\gamma_1|,
\]
which proves \eqref{eq:word-exact-matrices} (compare to Fried~\cite[p.~180]{Fried1982}). On every zero-handle, the local contractions compose to $(z_1,z_2)\mapsto(\alpha z_1,\beta z_2)$, proving \eqref{eq:origin-germ}.

Finally, we show the spectral radius agrees. Equation \eqref{eq:word-exact-matrices} applied inductively shows that for any $m\ge 1$
\[
 \sum_i(G_p(f)^m)_{ij}=\sum_W(G_p(w)^m)_{WV_j}.
\]
Both matrices are nonnegative, 
so Gelfand's formula yields
\[
 \mathrm{spr}(G_p(f))
 =\lim_{m\to\infty}(\sum_{ij}(G_p(f)^m)_{ij})^{1/m}
 =\lim_{m\to\infty}(16\sum_{VW}(G_p(w)^m)_{VW})^{1/m}
 = \mathrm{spr}(G_p(w)).
\]
\end{proof}

\subsection{Change of lattice}
\label{subsec:finite-covers}
\label{sec:equivariant-lemma2}
We now show that we can allow for a matrix $A$ to be given as a rational conjugate of the even-shear product $B$. We use Fried's covering argument \cite[Lemma~2]{Fried1982}.

\begin{proposition}
\label{thm:equivariant-lemma2}
Let $A,B\in\SL(4,\Z)$ be conjugate over $\Q$, with $A\equiv I\pmod2$, and let $f$ be the fitted map isotopic to $B$, given by Proposition~\ref{thm:equivariant-word}. Then there exists a finite covering of the $B$-torus by the $A$-torus that lifts $f$ to a diffeomorphism $g$ which is fitted with respect to the lifted handle filtration $H_A$, with
\[
 \spr G_p(g)=\spr G_p(w)\qquad\forall 0\le p\le4.
\]
The lifted isotopy commutes with the involution $\iota$, all 16 fixed point of $\iota$ are in zero-handles of $H_A$, and the restrictions of $g$ to the zero-handles of $H_A$ are complex linear maps as in Equation~\ref{eq:origin-germ}.
\end{proposition}

\begin{proof}
Regard $A$ and $B$ as the same linear map with invariant rational lattices $L_A,L_B\subset V$. Choose a positive integer $q$ with $qL_A\subset L_B$. Multiplication by $q$ gives an intertwining covering $V_{\R}/L_A\to V_{\R}/L_B$. Lift the isotopy from $B$ to $f$, starting at $A$. Uniqueness of lifting gives equivariance with respect to $\iota$. A fixed point of $\iota$ maps to a fixed point of $\iota$ downstairs, which is fixed throughout the isotopy.

Pull back the handles and their coordinates. The covering is injective on each lifted handle, so the sixteen fixed points of $\iota$ in $V_\R/L_A$ lie in distinct zero-handles. The local
linear maps in the zero handles for $V_\R/L_B$ lift to the same complex linear maps in zero handles of $H_A$. If the lattice identification reverses orientation, we simply choose the complex structures differently in $V_\R/L_A$.

To compute the spectral radius, we use induction to compute intersection of the powers and use Gelfand's formula again. By our construction, the same induction argument as in proof of Proposition~\ref{thm:equivariant-word} shows that there exists a fixed constant $C$ that depends only on the lifting, such that $\sum_{kl}(G_p(g)^m)_{kl}=C\cdot \sum_{ij}(G_p(f)^m)_{ij}$ for any $m\ge1$, therefore Gelfand's formula shows that $\mathrm{spr}(G_p(g))=\mathrm{spr}(G_p(f))=\mathrm{spr}(G_p(w)).$
\end{proof}

\begin{remark}
   Two integral matrices with the same characteristic polynomial, irreducible over $\Q$, are conjugate over $\Q$ by~\cite[\S12.2, Theorems~14--15]{DummitFoote2004}.  On the other hand, two integral matrices that are conjugate over $\Q$ need not be conjugate over $\Z$.
\end{remark} 

\subsection{The Kummer handles and the final fitting}
\label{sec:resolution}
From the earlier sections, any matrix $A$ satisfying the assumptions of Theorem~\ref{thm:mainrealization} is isotopic to an $\iota$-equivariant diffeomorphism $g$ in $\mathbb T^4$ that acts as complex linear map in neighborhoods of the fixed points of $\iota$. We next descend it to $\mathbb T^4/\iota$ with the descended map also denoted by $g$ for simplicity. We shall extend it to a diffeomorphism on the Kummer surface $X$ that preserves an appropriate handle filtration.

By our construction, all handles of $\T^4$ of index $\ge1$, and the zero-handles that does not include a fixed point of $\iota$ occur in pairs exchanged by $\iota$. Each pair descends to a handle in $X$, which we continue to denote by $H_j$.

As described in Section~\ref{subsec:FLconst}, resolving the quotient of a zero-handle centered at $p\in\mathcal P$ replaces it by a disk-bundle neighborhood $N_p$ of $E_p$. Write $N$ for one such neighborhood. The complex-linear map~\eqref{eq:origin-germ} extends over $N$; in the resolution coordinates~\eqref{eq:kummer-resolution-charts}, its extension is
\begin{align}
 (\rho,w)=(z_1^2,z_2/z_1)
   &\longmapsto(\alpha^2\rho,(\beta/\alpha)w),\notag\\
 (\rho',v)=(z_2^2,z_1/z_2)
   &\longmapsto(\beta^2\rho',(\alpha/\beta)v).
 \label{eq:descent-charts}
\end{align} 

We construct an appropriate handle decomposition of $N$, along with an extension $g$ to $N$ that preserves this handle filtration. 

\begin{lemma}\label{lem:handledecompN}
    There exists a handle decomposition of $N$ into a zero-handle $H^0$ and a two-handle $H^2$, such that 
\begin{itemize}
    \item for any descended one or two-handle $H_j\subset X$, we have $H^2\cap (H_j\cup g(H_j))=\varnothing$;
    \item the map given by Equation~\ref{eq:descent-charts} is isotopic to an injective smooth map $g_N\colon N\to N$ which agrees with Equation~\ref{eq:descent-charts} on the boundary of $N$ and $g_N(H^0)\Subset H^0$;
    \item the geometric intersection matrices of $g_N$ are $(1)$.
\end{itemize}
\end{lemma}

We postpone the proof to Section \ref{subsec:prooflehandecompN}.

We denote by $\tilde g$ the extension of $g$ to the whole manifold $X$ by extending $g$ to $g_N$ in each neighborhood of the exceptional sphere. We consider the handle decomposition of $X$ given by the descended handles $H_j$ together with the $16$ zero-handles and $16$ two-handles given by Lemma~\ref{lem:handledecompN}. By our construction, $\tilde g$ preserves the handle filtration of this decomposition.

The extended $\tilde g$ is in the same mapping class as $F_A$ by Lemma~\ref{lem:kummer-collar-path}.

Piecing the constructions together and computing the geometric intersection matrix proves Theorem~\ref{thm:mainrealization}. 

\begin{proof}[Proof of Theorem~\ref{thm:mainrealization}]
For any $A\in \mathrm{SL}(4,\Z)$ rationally conjugate to an integral matrix admitting an isentropic even-shear factorization, Propositions \ref{thm:equivariant-word} and \ref{thm:equivariant-lemma2}, along with our construction in this section and Lemma \ref{lem:kummer-collar-path} gives a diffeomorphism $\tilde g$ that is isotopic to $F_A$. Moreover, $\tilde g$ preserves the chosen handle filtration by the first two items of Lemma~\ref{lem:handledecompN}.

Moreover, the geometric intersection matrix of $\tilde g$ in index $2$ is of the form $\begin{pmatrix}
    \overline{G_2(g)}& 0\\C&I_{16}
\end{pmatrix}$, where $I_{16}$ is the geometric intersection matrix of the added handles, the entries of $C$ count intersections of images of descended cores with added cocores, and $\overline{G_2(g)}$ is the geometric intersection matrix of the descended handles. In every positive index, each quotient entry is the sum of the crossings from one lifted core to the two lifted cocores. Equivariance gives the same rule for matrix powers, whose total entry sums are therefore half those upstairs. Gelfand's formula gives equality of the spectral radii before and after taking the quotient. Consequently,
\[
 \spr G_2(\tilde g)
 =\max\{\spr\overline{G_2(g)},1\}
 =\spr G_2(g),
\]
since $\spr G_2(g)=\spr G_2(w)\ge1$. In indices $1,3,4$, resolution adds no handles, so $\spr G_p(\tilde g)=\spr G_p(g)$ there as well. In index $0$, both spectral radii are $1$.

Applying Shub-Sullivan fitting (Theorem \ref{thm:SS-fitting}) to $\tilde g$ gives an isotopic Axiom A structurally stable fitted diffeomorphism  $g_A$ with $\htop(g_A)=\log\max_{0\le p\le4}\mathrm{spr}(G_p(\tilde g))=\log\max_{0\le p\le4}\spr G_p(w).$

Finally, multiplication of exterior powers gives for any $0\le p\le 4$
\[
 |\Lambda^pB|
   \le |\Lambda^p\gamma_k|\cdots|\Lambda^p\gamma_1|
   =G_p(w).\]
while the isentropic hypothesis implies
\[
 \spr(\Lambda^uB)
 \ge\max_{0\le p\le4}\spr G_p(w).\]
Consequently
\[
 \htop(g_A)=\log\max_{0\le p\le4}\spr G_p(w)
   =\log \spr(\Lambda^uB)=\htop(B)=\htop(A)=\htop(F_A).\]
\end{proof}

\subsection{The family \texorpdfstring{$P_n$}{Pn}}
\label{subsec:Pn-family}
We now describe the explicit family $P_n$ which has an isentropic even-shear decomposition. More examples are given in Appendix \ref{app:explicit-examples}.

Recall that we take \begin{equation}
 P_n=E_{32}(2)E_{43}(2)E_{14}(2)E_{21}(2n)
 =\begin{pmatrix}1&0&0&2\\2n&1&0&0\\4n&2&1&0\\0&0&2&1\end{pmatrix}.
\end{equation} 
We have the following estimates.

\begin{proposition}
\label{prop:Pn-family}
For every $n\ge1$, the matrix $P_n$ has irreducible
characteristic polynomial $p_n(x)=(x-1)^4-16nx$, with roots
\[
 0<s_n<1<|z_n|=|\bar z_n|<\lambda_n,\qquad z_n\notin\R.
\]
The even-shear decomposition is isentropic and
\[
 \htop(F_{P_n})=\log(\lambda_n|z_n|^2)>\log(\lambda_n|z_n|)=\hhom(F_{P_n}).
\]
Moreover,
\begin{equation}\label{eq:family-growth}
 \htop(F_{P_n})=\log n+O(1),\qquad
 \hhom(F_{P_n})=\frac23\log n+O(1).
\end{equation}
\end{proposition}

\begin{proof}
A direct computation shows that $p_n$ is irreducible.

The graph of the polynomial is strictly decreasing in $(-\infty,1+(4n)^{1/3})$ and strictly increasing in $(1+(4n)^{1/3},\infty)$ and has exactly two real roots
 \begin{equation}\label{eq:snln}
    \frac{1}{16(n+1)}<s_n<\frac{1}{16n+3};\qquad n^{1/3}< \lambda_n<3n^{1/3}+3.
\end{equation} 
The identity $s_n\lambda_n|z_n|^2=1$ thus gives $|z_n|>1$. 
The matrix $P_n$ is non-negative and its Perron eigenvalue is $\lambda_n$, so
$\lambda_n>|z_n|$. The entropy formulas now follow from
\eqref{eq:two-scales-toral}--\eqref{eq:two-scales-k3}. Equation~\ref{eq:snln} then implies the asymptotic growth in \eqref{eq:family-growth}.

Let $G_p=|\Lambda^pE_{32}(2)|\cdot|\Lambda^pE_{43}(2)|\cdot|\Lambda^pE_{14}(2)|\cdot|\Lambda^pE_{21}(2n)|$. A direct computation of the wedge products shows that for every $n\ge1$,
\[
 \spr(G_1)=\spr(P_n)\le4n+3<1/s_n,\qquad
 \spr(G_2)\le12n+7<1/s_n,\qquad \spr(G_3)=\spr(\Lambda^3P_n)=1/s_n
\]
Thus $\max_p\spr(G_p)=1/s_n=\spr(\Lambda^3P_n)$, proving the composition is isentropic.
\end{proof}

We also show that these matrices give distinct mapping classes.
\begin{corollary}
\label{cor:Pn-distinct}
The isotopy classes
$ \mathcal{FL}_{P_n}$
are pairwise distinct for $n\ge1$.
\end{corollary}

\begin{proof}
A direct calculation gives the characteristic polynomial of $\Lambda^2P_n$ is
\begin{equation*}
\chi_{\Lambda^2P_n}(x)=x^6-6x^5+(15+64n)x^4-(256n^2+128n+20)x^3+(15+64n)x^2-6x+1.
\end{equation*}
Since $P_n\equiv I\pmod2$, the action of $F_{P_n}$ on the sixteen exceptional classes is the identity.  Consequently, the characteristic polynomial of action of $F_{P_n}$ on the second homology is 
\[
  (x-1)^{16}\chi_{\Lambda^2P_n}(x).
\]
Smoothly isotopic diffeomorphisms induce the same map on homology, so the classes $\mathcal{FL}_{P_n}$ are pairwise distinct.
\end{proof}

\subsection{Proof of Lemma~\ref{lem:handledecompN}}\label{subsec:prooflehandecompN}
We now prove Lemma~\ref{lem:handledecompN}
\begin{proof}

Let $N_i,1\le i\le 16$ be the neighborhoods of the 16 exceptional spheres. We denote by $\bar g$ the diffeomorphism on $X$, given by the descending of $g$ to $X-\cup N_i$ and Equation \ref{eq:descent-charts} in each $N_i$.

Let $K=\cup_j \big (\bar H_j\cap \partial N)\cup(\bar g(\bar H_j)\cap \bar N)\big)$ where the union ranges through all one and two-handles $H_j$. By the construction of $\bar g$, both $N$ and $N-K$ (up to corner rounding) can be isotopically retracted to $\bar g(N)$.

In the bundle coordinate $w=z_2/z_1$ as in Equation \ref{eq:descent-charts}, we may pick a handle decomposition of $N$ given by
\[
 B_\varepsilon=N\cap\{|w|\ge\varepsilon\}, \qquad J_\varepsilon=N\cap\{|w|\le\varepsilon\},
\]
where $B_\varepsilon$ includes the fiber over $w=\infty$.

$B_\varepsilon$ is a zero-handle and $J_\varepsilon$ is a two-handle attached with framing $-2$. The core and cocore of $J_\varepsilon$ are chosen to be
\[
 D_\varepsilon=E\cap\{|w|\le\varepsilon\}, \qquad
 L=N\cap\{w=0\},
\]
where $E$ is the exceptional sphere. 

We construct an isotopy $k_s$ of $N$ such that
\begin{equation}\label{eq:local-conjugacy-properties}
 k_s(\bar g(N))=\bar g(N),\qquad
 k_s\bar g=\bar gk_s\ \text{near }\partial N,\qquad
 k_1(L)\cap K=\varnothing.
\end{equation}

Indeed, $L\cap \partial N$ is homotopic to $S^1$, and $K\cap \partial N$ is a union of disjoint disks, so there exists an isotopy $b_s\colon \partial N\to \partial N$ with $b_1(L\cap \partial N)\Subset \partial N\setminus K$. We extend the map to the interior of $N$ as follows.
Let $\varphi_t\colon N\to N$ be the extension of the map $(z_1,z_2)\mapsto (\alpha^tz_1,\beta^tz_2)$, with $\varphi_1=\bar g|_N$.
For $x\in \partial N$, take $h_s(\varphi_t(x))=\varphi_t(b_s(x))$ if $t\in [0,3/2]$, $h_s(\varphi_t(x))=\varphi_t(b_{\chi(t)s}(x))$ where $\chi\colon [3/2,2]$ is $1$ near $3/2$ and $0$ near $2$.

Then $h_s\bar g=\bar gh_s$ and $h_1(L)\cap K=\varnothing$ in a neighborhood of $\partial N$,
and $h_s(\bar g(N))=\bar g(N)$. To make sure the $k_s(L)\cap K=\varnothing$ in all of $N$,
we further isotope $h_s$ in the interior of $N$ in each level set of
$\{\varphi_t(x): x\in \partial N\}$ to an isotopy $k_s$ such that $k_1(L)\cap K=\varnothing$
in each level set. This is possible since $K\cap \{\varphi_t(x): x\in \partial N\}$ is a union
of disjoint disks, and is empty for any sufficiently large $t$. Thus we get an isotopy $k_s$
satisfying Equation \ref{eq:local-conjugacy-properties}.

Fix such $k_s$ and choose a sufficiently small $\varepsilon$, such that $k_1(J_{2\varepsilon})\cap K=\varnothing$.  Take 
\[
 H^0=k_1(B_\varepsilon),\qquad
 H^2=k_1(J_\varepsilon),\qquad
 g_{N,s}=k_s\circ \bar g\circ k_s^{-1},
 \qquad g_N=g_{N,1}.
\]
The pieces $H^0,H^2$ give the required handle decomposition.
Since $k_1(J_\varepsilon)\Subset N-K$, we obtain
\[
 H^2\Subset X-\cup_{j}\bigl(H_j\cup g(H_j)\bigr)
\] where $H_j$ ranges over all descended one and two-handles.

Since $k_s\bar g=\bar gk_s\ \text{near }\partial N,$ the map $g_N$ agrees with $\bar g$ in a neighborhood of $\partial N$, and thus this isotopy extends by the original map outside $N$.

The map $\bar g$ multiplies $w$ by $\beta/\alpha>1$ which gives
$ \bar g(B_\varepsilon)\Subset B_\varepsilon,$
and conjugation gives
$g_N(H^0) =k_1\bigl(\bar g(B_\varepsilon)\bigr)  \Subset H^0.$

Finally, choose the cores and cocores of the new handles to be the $k_1$-images of the ones of $B_\varepsilon$ and $J_\varepsilon$. The zero-handle is sent to itself, so it has geometric intersection matrix $(1)$. For the two-handle,
\[
 \#\bigl(g_N(k_1(D_\varepsilon))\cap k_1(L)\bigr)
   =\#\bigl(\bar g(D_\varepsilon)\cap L\bigr)=1.
\] Therefore both geometric intersection matrices are $(1)$.

All corners can be rounded in a sufficiently small neighborhood to preserve
stated containment and disjointness properties.

\end{proof}

\section{Reducing entropy}
\label{sec:lowering}
In this section, we prove Theorem~\ref{thm:main} on the reduction of topological entropy. We use the area growth to bound geometric intersection between the image of the cores and the cocores, and then use Shub-Sullivan fitting theorem to use this as an upper bound for topological entropy of the fitted diffeomorphism.

\subsection{Area and geometric intersections}
\label{sec:area}
Fix a smooth Riemannian metric on a closed oriented $4$-manifold $M$. For a diffeomorphism $f$, write
\[
 \Dtwo{f}=\sup_{x\in M}\|\Lambda^2D_xf\|_{\mathrm{op}}.
\]
Geometrically, it describes the maximal area expansion: for any smooth embedded surface $D$, we have
\begin{equation}\label{eq:surface-area}
 \Area(f(D))\le\int_D\|\Lambda^2D_xf\|_{\mathrm{op}}\,dA(x)
             \le\Dtwo{f}\,\Area(D).
\end{equation}

A \emph{special handle presentation} of a $4$-manifold $M$ is a decomposition into one zero-handle, $r$ two-handles, and one four-handle. The Kummer surface $X$ admits such a presentation with $r=22$; a construction is given by Akbulut--Kirby~\cite[\S5, Corollary~5.3 and the Kummer example on pp.~128--130]{AkbulutKirby1980}.

The goal of this section is to prove the following.

\begin{proposition}\label{prop:area}
Suppose $M$ has a special handle presentation. Fix disjoint nonempty balls $U_-,U_+\subset M$. There is a constant $Q\ge1$, depending only on this presentation, the balls, and the metric, such that for every smooth diffeomorphism $f$, if $f$ is the identity map on $U_-\cup U_+$, then there exists a structurally stable fitted Smale diffeomorphism $g$ isotopic to $f$ with
\begin{equation}\label{eq:area-fitting}  \htop(g)\le\log( Q\Dtwo{f}).
\end{equation}
\end{proposition}

A fixed surface can have arbitrarily many transverse intersections with a disk of bounded area.
However, if we allow perturbations of the surface in all directions and take an average, the intersection can be bounded by the area. We use the following Crofton-type inequality. The submersion form of this upper bound is stated and proved in \cite[Lemma~5.3 and Remark~5.4]{CGG2024}, following Arnold~\cite{Arnold1990a,Arnold1990b}. For families of diffeomorphisms, see also the upper bound in \cite[Theorem~1.1]{KodatShub}. We give the local version needed here, with a proof for completeness of the paper.

\begin{lemma}\label{prop:incidence} Let $L_1,\ldots,L_r$ be compact embedded surfaces, possibly with boundary, in a Riemannian $4$-manifold. Let $\Phi_s$ be a smooth family of diffeomorphisms parametrized by $s\in \mathcal I\subset \R^4$ in a compact box, such that the map $ \mathcal I\longrightarrow M, s\longmapsto\Phi_s(y)$ is a submersion for any $y\in \cup_i L_i$.

Then there is a constant $c_1$, such that for any compact embedded surface $E$, for almost every $s\in \mathcal I$, the intersections $E\cap\Phi_s(L_i)$ are transverse and avoid both boundaries, and
\begin{equation}\label{eq:incidence}
 \int_{\mathcal I}\sum_i\#\bigl(E\cap\Phi_s(L_i)\bigr)\,ds
 \le c_1\Area(E).
\end{equation}
\end{lemma}

\begin{proof}
Fix $i$. We first show transversality at almost every point. For this proof, we use $A^\circ$ to denote the interior of a set.

For any embedded surface $E$, since $\Phi_s$ is a submersion, the set
\[
 Z=\{(s,y)\in\mathcal I^\circ\times L_i^\circ:                         \Phi_s(y)\in E^\circ\} \] is a smooth $4$-dimensional manifold. 
 Consider the projection $\pi\colon Z\to \mathcal I^\circ$, $\pi(s,y)=s$. Since $D_s\Phi_s(y)$ is surjective, $D\pi$ is surjective if and only if
\[
 T_xE+D_y\Phi_s(y)(T_yL_i)=T_xM.
\]
Thus every regular value of $\pi$ gives transverse interior intersections. Sard's theorem thus shows for almost every $s$, the intersection is transverse.

The same submersion argument applies when $L_i^\circ$ or $E^\circ$ is replaced by its boundary. The corresponding $Z$ has dimension $3$ or dimension $2$, so the projections to $\mathcal I$ therefore have measure-zero images by Sard's theorem. Outside these images, no intersection lies on either boundary.
Taking the union of the exceptional sets over the finitely many $i$ proves  almost everywhere transversality.

We next prove the inequality. Recall the map $(s,y)\longmapsto(\Phi_s(y),y)$ is a local diffeomorphism. By compactness, the domain $\mathcal I\times L_i$ can be covered by finitely many inverse charts. In each chart we can solve $\Phi_s(y)=x$ as $s=\sigma(x,y)$ for $\sigma\colon U\subset M\times L_i\to \mathcal I$ and the derivatives of $\sigma$ can be uniformly bounded. 
 
 The restriction of $\sigma$ to $(E\times L_i)\cap U$ has uniformly bounded Jacobian over all $\sigma$, with the bound independent of $E$. The change of coordinates formula gives
\[
 \int_{\mathcal I}
 \#\bigl\{(x,y)\in E\times L_i :\exists\sigma, \sigma(x,y)=s\bigr\}\,ds\le \sum_{\sigma} \int_{E\times L_i}|\mathrm{Jac}\;\sigma|
 \le C\,\Area(E)\Area(L_i).
\]
For fixed $s$, each pair counted on the left corresponds to the intersection point $x=\Phi_s(y)$, which is one-to-one within each chart. Therefore  $$\#\bigl(E\cap\Phi_s(L_i)\bigr) \le  \#\bigl\{(x,y)\in E\times L_i :\exists\sigma, \sigma(x,y)=s\bigr\}$$ for each $i$ with possible overcounts where the charts overlap. Summing also over $i$ proves \eqref{eq:incidence}, with a constant independent of $E$.
\end{proof}

We now prove Proposition~\ref{prop:area}.
\begin{proof}[Proof of Proposition~\ref{prop:area}]
We first pick the handle decomposition. Given $U_-, U_+$, applying an isotopy to the special handle decomposition if necessary, we may choose a special handle decomposition $M_0\subset M_2\subset M_4=M$ such that $M_0\Subset U_-$ and $U_+\Subset M_4\setminus M_2$. Fix the two-handle cores $D_j$ and cocores $L_i$.

We take refined levels
\begin{equation}\label{eq:positioned-balls}
 M_0\Subset N_0\subset N_2\Subset M,
 \qquad N_0\Subset U_-,\qquad
 \overline{M\setminus N_2}\Subset U_+
\end{equation}
where $N_0$ is a thickening of $M_0$ which is a $4$-ball and $N_2$ is a thickening of $N_0\cup M_2$ such that $M\setminus N_2 \Subset U_+$ is a $4$-ball isotopic to the four-handle. See left of Figure~\ref{fig:handle} for a schematic illustration.

Choose a diffeomorphism $\chi$ isotopic to the identity with
\begin{equation}\label{eq:chi}
 \chi(N_0)\Subset M_0,\qquad \chi(N_2)\Subset M_2.
\end{equation} See right of Figure~\ref{fig:handle} where the arrows illustrate the effect of $\chi$.

\begin{figure}
    \centering
\includegraphics[width=0.9\linewidth]{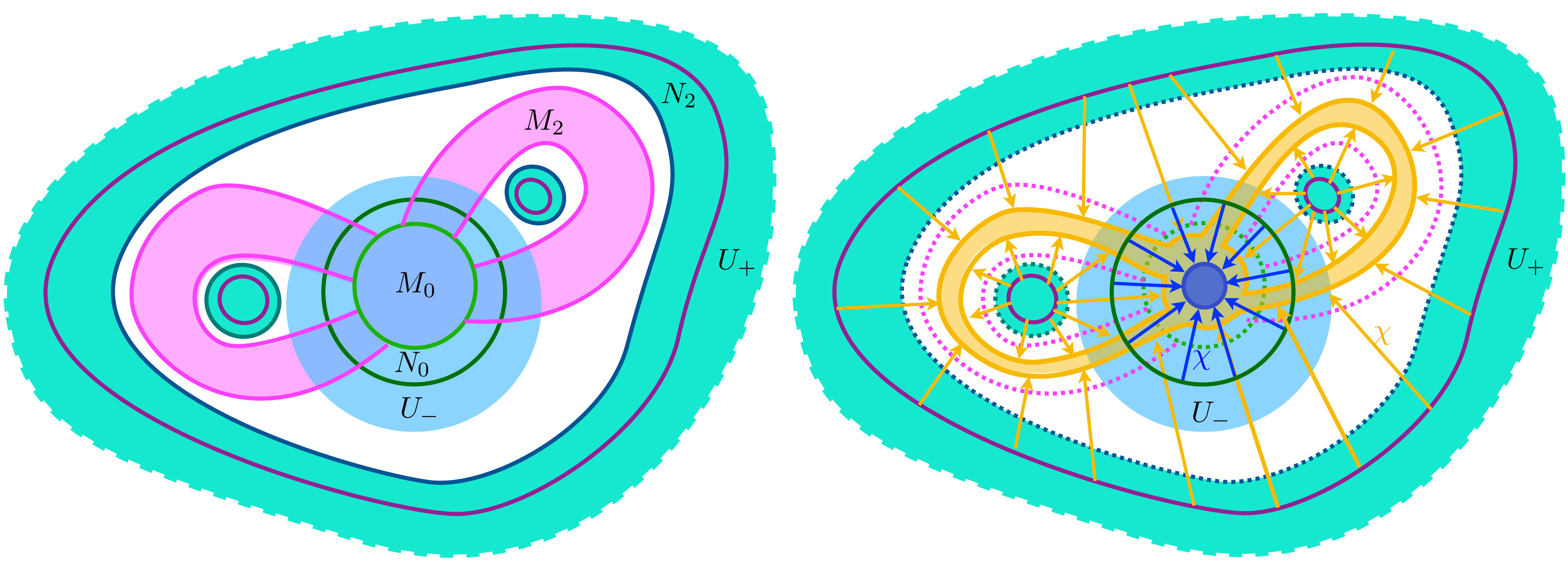}
 \caption{Schematic illustration of the refined levels and the
diffeomorphism $\chi$. Light blue and turquoise shading represent
$U_-$ and $U_+$, respectively.\\
Left: $M_0$ bounded by light green, $N_0$ by dark green. The pink bands together with $M_0$ represents $M_2$. The purple curves bound $N_2$.\\
Right: the blue and yellow arrows illustrate the action of $\chi$.}
    \label{fig:handle}
\end{figure}
Choose fixed vector fields $X_1,\ldots,X_4$ spanning $TM$ near $\bigcup_i L_i$ and supported away from the zero-handle core and the four-handle cocore. Let
\[
 \Phi_s=\operatorname{Fl}_{X_4}^{s_4}\circ\cdots\circ
             \operatorname{Fl}_{X_1}^{s_1},\qquad
 \chi_s=\Phi_s^{-1}\circ\chi.
\]
 Choose a fixed sufficiently small box $\mathcal I$ so that $\Phi_s(y)\colon \mathcal I\to X$ is a submersion for all $y\in \cup_i L_i$ and each $\chi_s$ still satisfies Equation~\ref{eq:chi}. The choices made so far are all independent of $f$.

Now since $f$ is the identity on $U_+\supset M\setminus N_2 $ and $ U_-\supset N_0$, we have $f(N_0)=N_0$ and $f(N_2)=N_2$.
Hence
\begin{equation}\label{eq:raw}
 \chi_s f(N_0)\Subset M_0,\qquad
 \chi_s f(N_2)=\chi_s(N_2)\Subset M_2.
\end{equation}

Therefore $\chi_s f$ preserves the indexed filtration $M_0\subset M_2\subset M$ for all $s$. 

For almost every $s$, all intersections are transverse and the crossing counts
\begin{equation}\label{eq:G}
 G_{ij}(s)=\#\bigl(\chi_sf(D_j)\cap L_i\bigr)
         =\#\bigl(\chi f(D_j)\cap\Phi_s(L_i)\bigr)
\end{equation}
are finite. 

Apply Lemma~\ref{prop:incidence} to $\Phi_s$ and $E=\chi f(D_j)$. Using \eqref{eq:surface-area}, we obtain
\begin{align}
 \frac1{\operatorname{vol}(\mathcal I)}
       \int_{\mathcal I}\sum_{i,j}G_{ij}(s)\,ds
 &\le\frac{c_1}{\operatorname{vol}(\mathcal I)}
            \sum_j\Area(\chi f(D_j))\notag\\
 &\le\frac{c_1\Dtwo{\chi}}{\operatorname{vol}(\mathcal I)}
            \sum_j\Area(D_j)\,\Dtwo{f}.
 \label{eq:averaged-fitting}
\end{align}

Pick $
 Q=1+\frac{c_1\Dtwo{\chi}}{\operatorname{vol}(\mathcal I)}
                   \sum_j\Area(D_j),$ which is independent of $f$.

By Equation~\ref{eq:averaged-fitting}, we may choose an $s_0$ such that $$\sum_{i,j}G_{ij}(s_0)\le \frac{c_1\Dtwo{\chi}}{\operatorname{vol}(\mathcal I)}
            \sum_j\Area(D_j)\,\Dtwo{f}\le Q\Dtwo{f}.$$

Theorem~\ref{thm:SS-fitting} gives a fitted $g$ isotopic to $\chi_{s_0}f$ and hence isotopic to $f$, for which the index $2$ geometric intersection matrix is $G(s_0)$. The zero- and four-handle matrices are $(1)$, so
\[ e^{\htop(g)}=\max\{1,\spr G(s_0)\}         \le \max\{1,\sum_{i,j}G_{ij}(s_0)\}\le Q\Dtwo{f}.
\]
Note $f$ is the identity on a nonempty open set which gives $\Dtwo{f}\ge1$.
This proves Equation~\eqref{eq:area-fitting}.
\end{proof}

\subsection{A cutoff with nearly optimal area growth}
\label{subsec:general-cutoff}
We next show that for any matrix $A\in \mathrm{SL}(4,\Z)$, there are representatives of $F_{A^k}$ whose area growth is asymptotically the same speed as the homological growth as $k\to\infty$.

\begin{lemma}\label{lem:general-cutoff}
Let $A\in\SL(4,\Z)$ satisfy $A\equiv I\pmod2$, and let
$0<\delta<1$. There exist $f_A\in\mathcal{FL}_A$, a neighborhood
$U$ of the exceptional spheres, and $C_\delta\ge1$ such that
$f_A|_U=\id$ and
\begin{equation}\label{eq:general-area-growth}
 \Dtwo{f_A^k}\le C_\delta
          e^{k(\hhom(F_A)+\delta)}\qquad\forall k\ge1.
\end{equation}
The neighborhood and constant may depend on $A$ and $\delta$.
\end{lemma}
\begin{proof}
 In the construction of the Farb-Looijenga diffeomorphism $F_A$(see Section~\ref{subsec:FLconst}), to extend the action of $A$ to the $16$ exceptional spheres, one chooses a path $A_t\colon [0,1]\to \mathrm{GL}^+(4,\R)$ where $A_1=A$ and $A_0\in \mathrm{GL}(2,\mathbb C)$. We show that there exists a choice with the following properties.
\begin{lemma}\label{lem:controlled-radial-path}
Fix $A\in\mathrm{SL}(4,\mathbb Z)$ and $0<\delta<1$.
There exist a Euclidean norm $\|\cdot\|_A$ on $\mathbb R^4$, a constant $\eta=\eta(A,\delta)>0$,
and a smooth path $A_t\in\mathrm{SL}(4,\mathbb R)$,
$0\le t\le1$, such that $$A_t=\mathrm{id},\quad t\in [0,\eta);\qquad A_t=A,\quad t\in (1-\eta,1]$$ and 
\[
\|\Lambda^2A_t\|_A
\le e^{\delta/2}e^{\hhom(F_A)},
\qquad
t\|A_t^{-1}\dot A_t\|_A
\le e^{\delta/4}-1.
\]
\end{lemma}

\begin{proof}[Proof of Lemma~\ref{lem:controlled-radial-path}]
Choose a Euclidean inner product such that
\[
\|\Lambda^2A\|_A
\le e^{\delta/2}e^{\hhom(F_A)}.
\]
This is possible by taking a real Jordan form whose nilpotent entries are arbitrarily small.

In the polar decomposition of $A$, join the identity to its orthogonal factor through special orthogonal matrices, and replace its positive-definite factor by real powers with exponent increasing from $0$ to $1$.
Multiplying these factors gives a preliminary path $B_t$ in $\mathrm{SL}(4,\mathbb R)$ with $B_t=\id$ for $0\le t<0.1$ and $B_t=A$ for $0.9<t<1$, such that $\|\Lambda^2B_t\|_A\le \|\Lambda^2A\|_A$ for all $t$.

We denote by $K_1=\sup_t\|B_t^{-1}\dot B_t\|_A$.
Choose $a>0$ sufficiently small such that 
\[
\frac{2K_1}{\log(1+a^{-2})}
\le e^{\delta/4}-1.
\]
Define $$A_t=B_{\frac{\log(1+t^2/a^2)}{\log(1+1/a^2)}}$$
This is a smooth reparameterization from $0$ to $1$, so there exists $\eta>0$, such that $A_t$ is the identity in $[0,\eta)$ and $A_t=A$ for $t\in (1-\eta,1]$. Since it is a reparameterization, we still have $$\|\Lambda^2A_t\|_A\le \|\Lambda^2A\|_A\le e^{\delta/2}e^{\hhom(F_A)}$$ for all $t$.

The chain rule gives the derivative estimate
\[
t\|A_t^{-1}\dot A_t\|_A
\le
\frac{2K_1t^2}{\log(1+a^{-2})(a^2+t^2)}
\le\frac{2K_1}{\log(1+a^{-2})}\le e^{\delta/4}-1.
\]
\end{proof}

Let $\eta$ be as in Lemma~\ref{lem:controlled-radial-path}. We equip the torus $\T^4$ with the Euclidean metric given by $\|\cdot\|_A$, and denote by $r_A(x):=\inf_{p_i}\|x-p_i\|_A$ where $p_i$ ranges over the $16$ fixed points of $\iota$. Take $b$ sufficiently small such that the sets $B_i=\{x\in \T^4: \|x-p_i\|_A\le b\}$ are disjoint, and take
\[
\sigma(x)=
\begin{cases}
p_i+A_{r_A(x)/b}(x-p_i),&x\in B_i\\
Ax,& r_A(x)\ge b.
\end{cases}
\]
This map is smooth and commutes with $\iota$, with $\sigma=\id$ for $r_A(x)\le b\eta$ and $\sigma=A$ in the complement of the disks.

For $x\in B_i\setminus\{p_i\}$, let $t=r_A(x)/b$. Then
\[
D_x\sigma(v)
=
A_t v+\frac{\langle x-p_i,v\rangle_A}{b\cdot r_A(x)}\dot A_t (x-p_i).
\]
which gives
\[
\left\|A_t^{-1}D_x\sigma(v)-v\right\|_A
\le t\|A_t^{-1}\dot A_t\|_A\,\|v\|_A.
\]
Therefore, by Lemma \ref{lem:controlled-radial-path}, we see that $D_x\sigma$ is invertible at every point and
\[
\|\Lambda^2D_x\sigma\|_A\le\|\Lambda^2A_t\|_A \left(1+t\|A_t^{-1}\dot A_t\|_A\right)^2\le e^\delta e^{\hhom(F_A)}.
\]
The same estimate holds near the fixed points $p_i$ and outside the balls since $\sigma$ is the identity near $p_i$, and $\|\Lambda^2A\|_A\le e^{\delta/2}e^{\hhom(F_A)}.$ 

In particular, $\sigma$ is a well-defined diffeomorphism of $\T^4$ that commutes with $\iota$ and is the identity in neighborhoods of $p_i$. It therefore descends and resolves to a smooth diffeomorphism $f_A$ of $X$, which is equal to the identity in a neighborhood $U$ of the exceptional spheres. Note that $U$ only depends on $\delta$ and $A$. By our construction and the independence of paths given in Lemma~\ref{lem:kummer-collar-path}, we have $f_A\in \mathcal{FL}_A$.

Equip $X$ with a smooth metric that agrees with the quotient of $\langle\cdot,\cdot\rangle_A$ outside $U$. Since $f_A|_U=\id$, both $U$ and its complement are invariant. In this metric, the preceding estimates give
\[
\sup_{x\in X}\|\Lambda^2D_xf_A\|_A
\le e^\delta e^{\hhom(F_A)}.
\]
Taking powers gives the following bound in the metric,
\[
\sup_{x\in X}\|\Lambda^2D_xf_A^k\|_A
\le e^{k\delta}e^{k\hhom(F_A)}.
\]
Finally, comparing this metric with the original fixed metric on $X$ gives a constant $C_\delta$, dependent on $\delta$ and $A$, but independent of $k$, such that for any $k\ge 1$, $$\sup_{x\in X}\|\Lambda^2(D_xf_A^k)\|\le C_\delta e^{k(h_{\mathrm{hom}}(F_A)+\delta)}.$$
\end{proof}

We now apply Proposition \ref{prop:area} to the iterates of $f_A$ to prove Theorem~\ref{thm:main}.

\begin{proof}[Proof of Theorem~\ref{thm:main}]
Apply Lemma~\ref{lem:general-cutoff} with $\delta=\min\{\varepsilon/2,1/2\}$ and choose disjoint coordinate balls $U_-,U_+\Subset U$.
Proposition~\ref{prop:area} applied to $f_A^k$ gives $g_k\in\mathcal{FL}_{A^k}$ with
\[
 \htop(g_k)\le k\bigl(\hhom(F_A)+\varepsilon/2\bigr)  +\log(QC_\delta).
\]
The constants are independent of $k$, so this proves the upper bound in \eqref{eq:main} for all sufficiently large $k$.
Yomdin's theorem~\cite{Yomdin1987} gives the lower bound $\htop(g_k)\ge\hhom(F_{A^k})=k\hhom(F_A)$.

For strict reduction, first note for that any $A\in \mathrm{SL}(4,\Z)$, there exists a power $q$ with $A^q\equiv I$ mod $2$. Order the eigenvalue moduli of $A^q$ as $r_1\ge r_2\ge r_3\ge r_4$. With three expanding eigenvalues, the difference $\htop(A^q)-\hhom(F_{A^q})$ is $\log r_3>0$; with one expanding eigenvalue, it is $-\log r_2>0$. Choosing $\varepsilon$ smaller than this difference and applying Equation~\eqref{eq:main} gives strict reduction.
\end{proof}

\subsection{A uniform estimate for the family $P_n$}
\label{sec:kummer}
For the family $P_n$, fixed cutoffs of the four elementary shears give a uniform estimate.

Choose a smooth odd nondecreasing function $\theta$ satisfying $\theta(x+1)=\theta(x)+1$, constant near the integers. Each $E_{ij}(2r)$ is isotopic to the toral map
\begin{equation}\label{eq:shear}
 F_{i,j,r}(x)=x+r\theta(2x_j)e_i\pmod{\Z^4}.
\end{equation}

Near each fixed point $p_j$ of $\iota\colon x\mapsto -x$, $\theta(2p_j)$ is an integer, so $F_{i,j,r}$ is the identity there. Denote its smooth Kummer descent by $\sigma_{ij,r}\in\mathcal{FL}_{E_{ij}(2r)}$. These maps fix a common neighborhood $U$ of the exceptional curves.
Set
\begin{equation}\label{eq:cutoff-products}
 \sigma_n=\sigma_{32,1}\circ\sigma_{43,1}\circ
              \sigma_{14,1}\circ\sigma_{21,n}.
\end{equation}
Then $[\sigma_n]=\mathcal{FL}_{P_n}$ and $\sigma_n|_U=\id$. Then computing the differentials and applying Proposition \ref{prop:area} gives the following result.

\begin{proposition}
\label{prop:Pn-quantitative}
There is $K\ge1$, independent of $n,k\ge1$, such that $\mathcal{FL}_{P_n^k}$ contains a structurally stable fitted Smale representative $g_{n,k}$ satisfying
\begin{equation}\label{eq:Pn-quantitative}
 \hhom(F_{P_n})\le\frac1k\htop(g_{n,k})
 \le\left(1-\frac{\lfloor k/3\rfloor}{k}\right)\log(n+1)+\log K.
\end{equation}
For each fixed $k\ge3$, this gives strict reduction for all sufficiently large $n$.
\end{proposition}

\begin{proof}
For the factors \eqref{eq:shear},
\[
 D_xF_{i,j,r}=E_{ij}\bigl(2r\theta'(2x_j)\bigr).
\]
The bounded derivative of $\theta$ gives a constant $c_0\ge1$, independent of $r$, such that
\[
 |\Lambda^2D_xF_{i,j,r}|\le c_0|\Lambda^2E_{ij}(2r)|.
\]

For this word, direct multiplication gives
\[
 |\Lambda^2E_{32}(2)|\,|\Lambda^2E_{43}(2)|
 \,|\Lambda^2E_{14}(2)|\,|\Lambda^2E_{21}(2n)|
 =|\Lambda^2P_n|.
\]
By our construction, there exists a neighborhood $U$ of the exceptional spheres, where $\sigma_n|_U=id$. Comparing the quotient flat metric with the fixed smooth metric on the complement of $U$ gives $c_1\ge1$, independent of
$n$, such that
\begin{equation}\label{eq:resolved-word-bound}
 \Dtwo{\sigma_n^k}
 \le c_1c_0^{4k}\bigl\|\,|\Lambda^2P_n|^k\bigr\|_{\mathrm{row}},
 \qquad k=1,2,3.
\end{equation}
On $U$ the derivative is the identity.

By construction $|\Lambda^2P_n|=nN+M$, where $N^3=0$, therefore, a direct computation shows that there exists $c>0$ such that for any $n\ge 1$,
\[
 \Dtwo{\sigma_n^3}\le c(n+1)^2,
 \qquad
 \Dtwo{\sigma_n^s}\le c(n+1)^s\quad(s=0,1,2).
\]
Write $k=3\lfloor k/3\rfloor +s$ with $s\in\{0,1,2\}$.
Applying the estimates to 
$\sigma_n^k=(\sigma_n^3)^{\lfloor k/3\rfloor}\circ\sigma_n^s$ gives
\begin{equation}\label{eq:word-area-growth}
 \Dtwo{\sigma_n^k}
 \le\bigl(\Dtwo{\sigma_n^3}\bigr)^{\lfloor k/3\rfloor}\Dtwo{\sigma_n^s}
 \le c^{{\lfloor k/3\rfloor}+1}(n+1)^{k-{\lfloor k/3\rfloor}}.
\end{equation}

Apply Proposition~\ref{prop:area} to fixed disjoint balls $U_-,U_+\Subset U$.
The resulting fitted representative satisfies
\[
 [g_{n,k}]=\mathcal{FL}_{P_n^k},\qquad
 \htop(g_{n,k})
 \le(k-{\lfloor k/3\rfloor})\log(n+1)+({\lfloor k/3\rfloor}+1)\log c+\log Q.
\]
Division by $k$ gives the upper bound in \eqref{eq:Pn-quantitative} and the lower bound follows from Yomdin's theorem~\cite{Yomdin1987}. 

For fixed $k\ge3$, $k-{\lfloor k/3\rfloor}<k$, whereas $\htop(F_{P_n^k})=k\log n+O_k(1)$ by Equation~\eqref{eq:family-growth}. This proves strict entropy reduction for sufficiently large $n$.
\end{proof}

\section{Nonattainment by Axiom A diffeomorphisms}
\label{sec:nonattainment}
In this section, we give an algebraic obstruction to realizing the homological entropy by Axiom A diffeomorphisms using the Lefschetz zeta function, following the approach of Fried~\cite[\S1]{Fried1980}. The results here work for any diffeomorphism $f$ on any connected closed manifold $M$ (not necessarily of dimension $4$).

\subsection{Equality in the Perron--Frobenius bound}
\label{sec:PFobstruction}
The following is a consequence of the equality case in Wielandt's comparison theorem~\cite{Wielandt1950}.

\begin{lemma}\label{lem:pf-equality}
Let $C,G$ be real square matrices where $|C_{ij}|\le G_{ij}$ entrywise. If $C$ has a nonzero eigenvalue $\mu$ with $|\mu|=\spr(G)$, then $\mu/|\mu|$ is a root of unity.
\end{lemma}

\begin{proof}
Write $\mu=r\zeta$ where $r\in \R_+$ and $|\zeta|=1$. In Frobenius normal form, $G$ is block upper triangular, and $C$ has the same zero blocks in the lower triangular part. Thus $\mu$ occurs in a block $C_0$, where $|C_0|\le G_0$ and the corresponding block is irreducible, and $\spr(C_0)=\spr(G_0)=r$.

Choose an eigenvector $C_0v=\mu v$ and take $x=|v|$ entrywise. Since $G_0$ has a strictly positive left eigenvector with eigenvalue $r$, both inequalities in $rx\le|C_0|x\le G_0x$ must be equalities. Hence $G_0x=rx$, $|C_0|=G_0$, and irreducibility of $G_0$ gives $x>0$.

For each entry, write $v_i=x_i\theta_i$ with $|\theta_i|=1$, and take $\epsilon_{ij}=\mathrm{sign}(C_0)_{ij}$. Then we have for each $j$, $$rx_i=(\zeta\theta_i)^{-1}\sum_j (C_0)_{ij}v_j=(\zeta\theta_i)^{-1}\sum_j (C_0)_{ij}\theta_jx_j=(\zeta\theta_i)^{-1}\sum_j\epsilon_{ij}(G_0)_{ij}\theta_jx_j=\sum_j(G_0)_{ij}(\epsilon_{ij}(\zeta\theta_i)^{-1}\theta_jx_j).$$ Since $x$ is the unique positive (up to scale) eigenvector of $G_0$ with eigenvalue $r$, this implies that, $\epsilon_{ij}(\zeta\theta_i)^{-1}\theta_j=1$ whenever $(G_0)_{ij}> 0$. Since $G_0$ is irreducible, there exists a directed cycle through entries with $(G_0)_{ij}> 0$ which gives $\zeta^a\in\{\pm1\}$ for some $a\in \Z_+$, and $\zeta^{2a}=1$.
\end{proof}

For the constructions given here using the Shub-Sullivan fitting, this already gives an obstruction to realizing the homological entropy by the topological entropy.

The signed intersection matrices induce the homology action and are dominated entrywise by the geometric intersection matrices. Therefore, if the induced homological action $f_*$ has an eigenvalue $|\mu|=e^{\hhom(f)}$ with $\mu/|\mu|$ not a root of unity, then  Lemma~\ref{lem:pf-equality} shows that any fitted diffeomorphism $g$ isotopic to $f$ must have $h_{top}(g)>\hhom(f)$.

The same argument applies more generally to any Smale diffeomorphism following Bowen--Franks~\cite{BowenFranks1977}.

\subsection{The Lefschetz zeta function and symbolic factorization}
\label{sec:zeta}

Let $f$ be a diffeomorphism on a closed manifold $M$, let $f_{*j}$ be the induced action on $H_j(M,\CC)$. The (homological) \emph{Lefschetz number} of $f$ is
\[
 L(f)=\sum_{j=0}^{\dim M}(-1)^j\operatorname{tr}(f_{*j}).
\]

If the fixed points of $f^n$ are isolated, the Lefschetz--Hopf theorem gives
\[
 L(f^n)=\sum_{x\in\operatorname{Fix}(f^n)}
                         \operatorname{ind}_x(f^n),
 \qquad
 \operatorname{Fix}(f^n)=\{x:f^n(x)=x\}.
\]

The \emph{Lefschetz zeta function} of $f$ is
\begin{equation}\label{eq:lefschetz-zeta}
 \zeta_L(f,t)
 =\exp\left(\sum_{n\ge1}L(f^n)\frac{t^n}{n}\right)=\prod_{j\ge0}\det(I-tf_{*j})^{(-1)^{j+1}}.
\end{equation}

Suppose now that $f$ is Axiom~A. Every point fixed by $f^n$ is hyperbolic (hence isolated), and its fixed-point index is
\[
 \operatorname{ind}_x(f^n)
 =\operatorname{sgn}\det(I-D_xf^n).
\]

In a basic set $\Lambda$ of $f$, take $u=\dim E^u|_\Lambda$. Then for every periodic point $x\in\operatorname{Fix}(f^n)\cap\Lambda$,
\begin{equation}\label{eq:hyperbolic-index-sign}
 \operatorname{ind}_x(f^n)
 =(-1)^u\operatorname{sgn}
                \det(D_xf^n|_{E_x^u}).
\end{equation}

The following is a signed version of Manning's symbolic construction~\cite{Manning1971}, which writes the Lefschetz zeta function of an Axiom A diffeomorphism as a rational function in terms of the subshift information; see also Ruelle \cite[p.~154]{Ruelle1976}.

\begin{proposition}\label{prop:signed-Markov-factorization}
Let $\Lambda$ be a basic set of an Axiom~A diffeomorphism $f$. There are finitely many integral square matrices $C_\nu,G_\nu$ and signs $\epsilon_\nu\in\{\pm1\}$ such that
\[
 G_\nu\ge0,\qquad |C_\nu|\le G_\nu,\qquad
 \log\spr(G_\nu)\le\htop(f|_\Lambda),
\]
and
\begin{equation}\label{eq:signed-basic-factorization}
 \exp\left(\sum_{n\ge1}
   \sum_{x\in\operatorname{Fix}(f^n)\cap\Lambda}
       \operatorname{ind}_x(f^n)\frac{t^n}{n}\right)
 =\prod_\nu\det(I-tC_\nu)^{\epsilon_\nu}.
\end{equation}
\end{proposition}

\begin{proof}[Proof sketch]
Apply Manning's auxiliary symbolic codings \cite{Manning1971}.
There exists auxiliary shifts $(\Sigma_\nu,\sigma_\nu)$  and finite-to-one coding maps $\pi_\nu:\Sigma_\nu\to\Lambda$ with
$\pi_\nu\sigma_\nu=f\pi_\nu$ on an invariant subset
of $\Lambda$. So the entropy $\htop(\sigma_\nu)\le \htop(f|_\Lambda)$.

The pullback of $E^u$ to each auxiliary shift is orientable, and the sign of $Df$ only depend on a bounded part of the word. By passing to a higher-block presentation of the subshift, the sign of $Df$ only depend on the current word. Therefore, we may define the adjacency matrix $G_\nu$ and the signed adjacency matrix $C_\nu$ which satisfy
\[
 |C_\nu|\le G_\nu,\qquad
 \log\spr(G_\nu)\le\htop(f|_\Lambda).
\]

Manning's periodic-point counting identity \cite{Manning1971}
gives signs $a_\nu\in\{\pm1\}$ such that, for every $n\ge1$ and
$x\in\operatorname{Fix}(f^n)\cap\Lambda$,
\begin{equation}\label{eq:Manningcount}
     \sum_\nu a_\nu
 \#\bigl(\operatorname{Fix}(\sigma_\nu^n)\cap\pi_\nu^{-1}(x)\bigr)
 =1.
\end{equation}

By the definition of the transition weights,
\[
 \operatorname{tr}(C_\nu^n)
 =\sum_{y\in\operatorname{Fix}(\sigma_\nu^n)}
   \operatorname{sgn}\det
   \left(D_{\pi_\nu(y)}f^n|_{E^u_{\pi_\nu(y)}}\right).
\]
Multiplying the Equation~\eqref{eq:Manningcount} by $\operatorname{ind}_x(f^n)$
and summing over $x$, Equation~\eqref{eq:hyperbolic-index-sign}
therefore gives
\[
 \sum_{x\in\operatorname{Fix}(f^n)\cap\Lambda}
       \operatorname{ind}_x(f^n)
 =(-1)^u\sum_\nu a_\nu\operatorname{tr}(C_\nu^n).
\]
Using the formal identity
\[
 \exp\left(\sum_{n\ge1}\operatorname{tr}(C_\nu^n)\frac{t^n}{n}\right)
 =\det(I-tC_\nu)^{-1},
\]
we obtain
\[
 \exp\left(
   \sum_{n\ge1}\frac{t^n}{n}
   \sum_{x\in\operatorname{Fix}(f^n)\cap\Lambda}
       \operatorname{ind}_x(f^n)
 \right)
 =\prod_\nu\det(I-tC_\nu)^{(-1)^{u+1}a_\nu}
\]
which gives~\eqref{eq:signed-basic-factorization} with $\epsilon_\nu=(-1)^{u+1}a_\nu$.
\end{proof}

\subsection{The nonattainment criterion}
\label{subsec:peripheral-poles}

By Equation~\eqref{eq:lefschetz-zeta}, a nonzero complex number $\nu$ has order 
\[
 \sum_j(-1)^{j+1}
       \operatorname{mult}_{\mathrm{alg}}(\nu^{-1};f_{*j}),
\] in $\zeta_L(f,t)$,
where $\operatorname{mult}_{\mathrm{alg}}$ denotes algebraic multiplicity. Therefore, for an eigenvalue $\mu$ of $f_*$, its reciprocal $\mu^{-1}$ is a zero or pole of $\zeta_L(f,t)$ if and only if $ \sum_j(-1)^{j+1}\operatorname{mult}_{\mathrm{alg}}(\mu;f_{*j})\neq 0$. For such $\mu$, we may apply Lemma \ref{lem:pf-equality} and Proposition \ref{prop:signed-Markov-factorization} to give an obstruction to minimizing entropy.

\begin{theorem}
\label{thm:axiomAobstruction-general}
Suppose $f_*$ has an eigenvalue $\mu$ such that
\[
 |\mu|=e^{\hhom(f)},\qquad
 \sum_j(-1)^{j+1}
       \operatorname{mult}_{\mathrm{alg}}(\mu;f_{*j})\ne0,
\]
and $\mu/|\mu|$ is not a root of unity.
Then no Axiom~A diffeomorphism isotopic to $f$ has entropy
$\hhom(f)$.
\end{theorem}

\begin{proof}
Suppose there exists an Axiom A diffeomorphism $g$ isotopic to $f$ with $\htop(g)=\hhom(f)$. Since $g_*=f_*$, the homological formula \eqref{eq:lefschetz-zeta} gives a zero or pole of $\zeta_L(g,t)$ at $t=\mu^{-1}$, where
\[
 |\mu|=e^{\htop(g)}.
\]
On the other hand, since $g$ is Axiom $A$, the Lefschetz--Hopf formula and Proposition~\ref{prop:signed-Markov-factorization} express $\zeta_L(g,t)$ as a finite product of factors $\det(I-tC_\nu)^{\epsilon_\nu}$, with
\[
 |C_\nu|\le G_\nu,\qquad
 G_\nu\ge0,\qquad
 \spr(G_\nu)\le e^{\htop(g)}.
\]
Since $\mu^{-1}$ is a zero or pole of this product, $\det(I-\mu^{-1}C_\nu)=0$ for some $\nu$. Thus $\mu$ is an eigenvalue of some $C_\nu$, and
\[
 |\mu|\le\spr(C_\nu)\le\spr(|C_\nu|)
 \le\spr(G_\nu)\le e^{\htop(g)}=|\mu|.
\]
Therefore, Lemma~\ref{lem:pf-equality} implies that $\mu/|\mu|$ is a root of unity, which poses a contradiction.
\end{proof}

\begin{corollary}\label{cor:even-homology-obstruction}
Suppose $H_j(M;\CC)=0$ for every odd $j$.
If $f_*$ has an eigenvalue $|\mu|=e^{\hhom(f)}$ such that $\mu/|\mu|$ is not a root of unity, then for every $k\ge1$, no Axiom~A diffeomorphism isotopic to $f^k$ has entropy $\hhom(f^k)$.
\end{corollary}

\begin{proof}
Let $\mu$ be such an eigenvalue. For every $k\ge1$, $\mu^k$ is an eigenvalue of $(f^k)_*$ with
\[
 |\mu^k|=e^{k\hhom(f)}=e^{\hhom(f^k)}.
\]
and $\mu^k/|\mu|^k$ is not a root of unity. Odd homology vanishes, so we automatically have $\sum_j(-1)^{j+1}
       \operatorname{mult}_{\mathrm{alg}}(\mu^k;f^k_{*j})\ne0.$
Applying Theorem~\ref{thm:axiomAobstruction-general} to $f^k$ shows that no Axiom~A diffeomorphism isotopic to $f^k$ has entropy $\hhom(f^k)$.
\end{proof}

For a closed simply connected oriented $4$-manifold, odd
homology vanishes. If $f$ preserves orientation, its actions
on $H_0$ and $H_4$ are both the identity, so
\begin{equation}\label{eq:lefzetak3}
 \zeta_L(f,t)
 =\frac{1}{(1-t)^2\det(I-tf_{*2})}.
\end{equation}
Thus, the obstruction applies to the maximal modulus eigenvalue of $f_{*2}$.

\subsection{The explicit family $P_n$}
\label{subsec:phase-family}

We now verify the obstruction for an infinite subfamily of the matrices $P_n$. By Dirichlet's theorem, there are infinitely many primes $\ell\equiv1\pmod{33}$.

\begin{proposition}\label{prop:phase-family}
Let $\ell$ be a prime with $\ell\equiv1\pmod{33}$, and let the eigenvalues of $P_\ell$ be $$0<s_\ell<1<|z_\ell|=|\bar z_\ell|<\lambda_\ell$$ as in Proposition~\ref{prop:Pn-family}.
Then $\mu_\ell=\lambda_\ell z_\ell$ is an eigenvalue of $\Lambda^2P_\ell$ of maximal modulus, and $\mu_\ell/|\mu_\ell|$ is not a root of unity.
\end{proposition}

\begin{proof}
Since $ \lambda_\ell>|z_\ell|>1>s_\ell>0,$ we have $|\mu_\ell|=\spr(\Lambda^2P_\ell)$, and $\mu_\ell/|\mu_{\ell}|=z_\ell/|z_\ell|$.

Recall that $p_\ell(x)=(x-1)^4-16\ell x$.
The congruence on $\ell$ gives
\[
 p_\ell(x)\equiv x^4-x^3+x+1\pmod3,
 \qquad
 p_\ell(x)\equiv(x-5)(x^3+x^2+2)\pmod{11}.
\]
The quartic over $\mathbb F_3$ and the cubic over
$\mathbb F_{11}$ are irreducible. Moreover, the discriminant
\begin{equation}\label{eq:disc-family}
 \Delta_\ell=\operatorname{disc}(p_\ell)
 =-2^{16}\ell^3(27\ell+16)
\end{equation}
is divisible by neither $3$ nor $11$.
By Dedekind's theorem, this shows the Galois group has a $4$-cycle and a $3$-cycle. A subgroup of $S_4$ containing both must be $S_4$.

Let $K$ be the splitting field of $p_\ell$.
Since the abelianization of $S_4$ is $C_2$, every cyclotomic subfield of $K$ has degree at most two. Its unique quadratic subfield is $ \Q(\sqrt{\Delta_\ell})$. The prime $\ell$ has odd valuation in $\Delta_\ell$.
Thus this quadratic field is neither $\Q(i)$ nor $\Q(\sqrt{-3})$. So the only roots of unity in $K$ are $\pm1$.

If $z_\ell/|z_\ell|$ were a root of unity, then $z_\ell/\overline z_\ell$ would be a root of unity in $K$.
It is not $1$, since $z_\ell$ is nonreal. If $z_\ell/\bar z_\ell=-1$, then $z_\ell=iy$ is a root of $p_\ell$, which  gives \[ y^2=4\ell+1,\qquad y^4-6y^2+1=0.\] This implies
\[
 16\ell^2-16\ell-4=0,
\] which is impossible for an integer $\ell$.

Therefore, $z_\ell/| z_\ell|=\mu_\ell/|\mu_\ell|$ is not a root of unity.
\end{proof}

Proposition~\ref{prop:phase-family} combined with Corollary~\ref{cor:even-homology-obstruction} shows that no Axiom A diffeomorphism isotopic to $F_{P_\ell^k}$ can have entropy $\hhom(F_{P_\ell^k})$, which proves Theorem~\ref{thm:axiomAobstruction}.

\appendix
\section{Further examples}
\label{app:explicit-examples}

We first give an example of a family of matrices admitting isentropic even shear decomposition with unstable direction $2$.

\begin{example}
\label{ex:two-two}
For integers $r,s\ge1$, consider the block-diagonal shear product
\[
 P^{\mathrm{split}}_{r,s}
 =E_{21}(2)E_{12}(2r)E_{43}(2)E_{34}(2s)
 =\begin{pmatrix}
 1&2r&0&0\\
 2&1+4r&0&0\\
 0&0&1&2s\\
 0&0&2&1+4s
 \end{pmatrix}.
\]
Each $2$-dimensional block has determinant $1$ and trace greater than
$2$, so it has one positive eigenvalue greater than $1$ and its
reciprocal. Thus $P^{\mathrm{split}}_{r,s}$ is hyperbolic of unstable
dimension $2$ and is congruent to $I$ modulo $2$.
Every factor is a positive adjacent elementary shear. All its minors
are nonnegative, so its exterior-power matrices in the ordered wedge
bases are entrywise nonnegative. For the displayed word $w$,
\[
 G_p(w)=\Lambda^pP^{\mathrm{split}}_{r,s},\qquad
 \max_{0\le p\le4}\spr(G_p(w))
 =\spr(\Lambda^2P^{\mathrm{split}}_{r,s}).
\]
Theorem~\ref{thm:mainrealization}, applied with $A=B=P^{\mathrm{split}}_{r,s}$, therefore gives a structurally stable fitted
representative $g$ with
\[
 [g]=\mathcal{FL}_{P^{\mathrm{split}}_{r,s}},\qquad
 \htop(g)=\htop(P^{\mathrm{split}}_{r,s})
 =\hhom(F_{P^{\mathrm{split}}_{r,s}}).
\]
The two quadratic factors of its characteristic polynomial
correspond to the two invariant coordinate planes.
\end{example}

We also give an example of two integral matrices that are rationally conjugate but not integrally conjugate.

\begin{example}
\label{ex:two-classes}
Set
\begin{align*}
 L&=E_{21}(12)E_{32}(10)E_{43}(6)E_{21}(2)E_{32}(2)E_{21}(2),\\
 U&=E_{12}(2)E_{23}(2)E_{12}(4)E_{34}(2)E_{23}(2)E_{12}(12),
\end{align*}
and put
\[
 B_+=LU=
 \begin{pmatrix}
 1&18&16&8\\16&289&260&132\\44&804&753&402\\24&444&438&253
 \end{pmatrix}.
\]
Direct multiplication gives
\[
 L=\begin{pmatrix}1&0&0&0\\16&1&0&0\\44&12&1&0\\24&12&6&1\end{pmatrix},
 \qquad
 U=\begin{pmatrix}1&18&16&8\\0&1&4&4\\0&0&1&2\\0&0&0&1\end{pmatrix}.
\]
A direct determinant calculation gives
\begin{equation}\label{eq:pplus}
 p_+(x)=x^4-1296x^3+37630x^2-43440x+1.
\end{equation}
Modulo $7$ this is $\overline p_+(x)=x^4-x^3-2x^2+2x+1$, and
\[
 x^{49}-x\equiv-2x-3\pmod{\overline p_+(x)}.
\]
The root of the remainder is $2$, whereas $\overline p_+(2)=5$.
Thus $\gcd(\overline p_+,x^{49}-x)=1$. Every reducible quartic
over $\mathbb F_7$ has an irreducible factor of degree at most two,
so $p_+$ is irreducible over $\Q$.

The signs of $p_+$ at the endpoints of
\[
 (0,10^{-3}),\qquad(1,2),\qquad(28,29),\qquad(1266,1267)
\]
are, respectively, $(+,-)$, $(-,+)$, $(+,-)$, and $(-,+)$.
These four disjoint intervals contain all its roots. In particular,
$B_+$ is hyperbolic with three expanding eigenvalues. Every factor
in its word is a positive adjacent shear and hence has nonnegative
minors. For the displayed word $w_+$, therefore,
\[
 G_p(w_+)=\Lambda^p B_+,\qquad
 \max_p\spr G_p(w_+)=\spr(\Lambda^3 B_+).
\]
The word is an isentropic even-shear factorization.

Now take $D=\operatorname{diag}(2,1,1,1)$ and
\[
 C_+=DB_+D^{-1}=
 \begin{pmatrix}
 1&36&32&16\\8&289&260&132\\22&804&753&402\\12&444&438&253
 \end{pmatrix}.
\]
Both matrices belong to $\SL(4,\Z)$ and are congruent to $I$
modulo two. They are rationally conjugate, but not conjugate in
$\mathrm{GL}(4,\Z)$, because
\[
 \operatorname{SNF}(B_+-I)=\operatorname{diag}(2,2,2,888),\qquad
 \operatorname{SNF}(C_+-I)=\operatorname{diag}(2,2,4,444).
\]
The positive gcds of the minors of orders $1,2,3,4$ are
$(2,4,8,7104)$ and $(2,4,16,7104)$, respectively. Integral conjugacy
would preserve these Smith normal forms~\cite{DummitFoote2004}.
Theorem~\ref{thm:mainrealization} transfers the realization from
$B_+$ to $C_+$.
\end{example}


\begin{thebibliography}{99}
\bibitem{AkbulutKirby1980}
S.~Akbulut and R.~Kirby, \emph{Branched covers of surfaces in
$4$-manifolds}, Math. Ann. \textbf{252} (1980), 111--131.
\href{https://doi.org/10.1007/BF01420118}{doi:10.1007/BF01420118}.

\bibitem{Arnold1990a}
V.~I.~Arnold, \emph{Dynamics of complexity of intersections},
Bol. Soc. Brasil. Mat. (N.S.) \textbf{21} (1990), 1--10.
\href{https://doi.org/10.1007/BF01236277}{doi:10.1007/BF01236277}.

\bibitem{Arnold1990b}
V.~I.~Arnold, \emph{Dynamics of intersections}, in
\emph{Analysis, et cetera}, P.~H.~Rabinowitz and E.~Zehnder (eds.),
Academic Press, Boston, MA, 1990, 77--84.

\bibitem{BaeLee2025}
H.~Bae and S.~Lee, \emph{A comparison of categorical and topological
entropies on Weinstein manifolds}, Nagoya Math. J. \textbf{259}
(2025), 423--452.
\href{https://doi.org/10.1017/nmj.2025.3}{doi:10.1017/nmj.2025.3}.
\href{https://arxiv.org/abs/2208.14597}{arXiv:2208.14597}.

\bibitem{Bowen1970}
R.~Bowen, \emph{Markov partitions for Axiom A diffeomorphisms},
Amer. J. Math. \textbf{92} (1970), 725--747.

\bibitem{Bowen1971}
R.~Bowen, \emph{Entropy for group endomorphisms and homogeneous spaces},
Trans. Amer. Math. Soc. \textbf{153} (1971), 401--414.
\href{https://doi.org/10.1090/S0002-9947-1971-0274707-X}{doi:10.1090/S0002-9947-1971-0274707-X}.

\bibitem{BowenFranks1977}
R.~Bowen and J.~Franks, \emph{Homology for zero-dimensional
nonwandering sets}, Ann. of Math. (2) \textbf{106} (1977), no.~1,
73--92.
\href{https://doi.org/10.2307/1971159}{doi:10.2307/1971159}.


\bibitem{CGG2024}
E.~\c{C}ineli, V.~L.~Ginzburg, and B.~Z.~G\"urel,
\emph{Topological entropy of Hamiltonian diffeomorphisms: a persistence
homology and Floer theory perspective}, Math. Z. \textbf{308} (2024),
Paper No.~73, 38 pp.
\href{https://doi.org/10.1007/s00209-024-03627-0}{doi:10.1007/s00209-024-03627-0}.
\href{https://arxiv.org/abs/2111.03983}{arXiv:2111.03983}.

\bibitem{Davenport2000}
H.~Davenport, \emph{Multiplicative Number Theory}, third edition,
revised by H.~L.~Montgomery, Graduate Texts in Mathematics, vol.~74,
Springer-Verlag, New York, 2000.

\bibitem{DummitFoote2004}
D.~S.~Dummit and R.~M.~Foote, \emph{Abstract Algebra}, third edition,
John Wiley \& Sons, Hoboken, NJ, 2004.

\bibitem{EellsSampson1964}
J.~Eells, Jr., and J.~H.~Sampson, \emph{Harmonic mappings of Riemannian manifolds},
Amer. J. Math. \textbf{86} (1964), 109--160.
\href{https://doi.org/10.2307/2373037}{doi:10.2307/2373037}.

\bibitem{FarbLooijenga2025}
B.~Farb and E.~Looijenga, \emph{Entropy-minimizing diffeomorphisms of
pseudo-Anosov type on K3 surfaces}, preprint, 2025.
\href{https://arxiv.org/abs/2507.13139}{arXiv:2507.13139}.

\bibitem{Fried1980}
D.~Fried, \emph{Efficiency vs. hyperbolicity on tori}, in
\emph{Global Theory of Dynamical Systems}, Z.~Nitecki and
C.~Robinson (eds.), Lecture Notes in Mathematics, vol.~819,
Springer, Berlin, 1980, 175--189.
\href{https://doi.org/10.1007/BFb0086987}{doi:10.1007/BFb0086987}.


\bibitem{Fried1982}
D.~Fried, \emph{Isentropic fitting of Anosov automorphisms},
Ergodic Theory Dynam. Systems \textbf{2} (1982), 173--183.
\href{https://doi.org/10.1017/S0143385700001498}{doi:10.1017/S0143385700001498}.

\bibitem{GompfStipsicz1999}
R.~E.~Gompf and A.~I.~Stipsicz, \emph{4-Manifolds and Kirby Calculus},
Graduate Studies in Mathematics, vol.~20, American Mathematical
Society, Providence, RI, 1999.

\bibitem{Gromov1987}
M.~Gromov, \emph{Entropy, homology and semialgebraic geometry},
S\'eminaire Bourbaki, Vol.~1985/86, Exp.~663,
Ast\'erisque \textbf{145--146} (1987), 225--240.
\href{https://www.numdam.org/item/SB_1985-1986__28__225_0/}{Numdam}.

\bibitem{KodatShub}
A.~Kodat and M.~Shub, \emph{An average intersection estimate for families
of diffeomorphisms}, preprint, 2024.
\href{https://arxiv.org/abs/2403.17349}{arXiv:2403.17349}.

\bibitem{Mane}
R.~Ma\~n\'e, \emph{A proof of the $C^1$ stability conjecture},
Inst. Hautes \'Etudes Sci. Publ. Math. \textbf{66} (1987), 161--210.
\href{https://doi.org/10.1007/BF02698931}{doi:10.1007/BF02698931}.

\bibitem{Manning1971}
A.~Manning, \emph{Axiom A diffeomorphisms have rational zeta functions},
Bull. London Math. Soc. \textbf{3} (1971), 215--220.
\href{https://doi.org/10.1112/blms/3.2.215}{doi:10.1112/blms/3.2.215}.

\bibitem{McMullen2002}
C.~T.~McMullen, \emph{Dynamics on K3 surfaces: Salem numbers and Siegel disks},
J. Reine Angew. Math. \textbf{545} (2002), 201--233.
\href{https://doi.org/10.1515/crll.2002.036}{doi:10.1515/crll.2002.036}.

\bibitem{Milne2022}
J.~S.~Milne, \emph{Fields and Galois Theory}, version~5.10,
2022, 144 pp.
\href{https://www.jmilne.org/math/CourseNotes/FT.pdf}{Available online}.

\bibitem{OpenAI2026}
OpenAI, \emph{A $C^1$ counterexample to the entropy conjecture},
preprint, September~25, 2026.
\href{https://github.com/openai/math/blob/main/preprints/A-C1-Counterexample-to-the-Entropy-Conjecture-September-25-2026/article.pdf}{GitHub preprint}.

\bibitem{deRezendeVillapouca2017}
K.~A.~de Rezende and M.~G.~Villapouca,
\emph{Discrete Conley index theory for zero dimensional basic sets},
Discrete Contin. Dyn. Syst. \textbf{37} (2017), no.~3, 1359--1387.

\bibitem{Robbin1971}
J.~W.~Robbin, \emph{A structural stability theorem},
Ann. of Math. (2) \textbf{94} (1971), 447--493.

\bibitem{Robinson1976}
C.~Robinson, \emph{Structural stability of $C^1$ diffeomorphisms},
J. Differential Equations \textbf{22} (1976), 28--73.
\href{https://doi.org/10.1016/0022-0396(76)90004-8}{doi:10.1016/0022-0396(76)90004-8}.

\bibitem{Ruelle1976}
D.~Ruelle, \emph{Generalized zeta-functions for Axiom A basic sets},
Bull. Amer. Math. Soc. \textbf{82} (1976), 153--156.
\href{https://www.ihes.fr/~ruelle/PUBLICATIONS/[44].pdf}{Author's copy}.

\bibitem{Shub}
M.~Shub, \emph{Dynamical systems, filtrations and entropy},
Bull. Amer. Math. Soc. \textbf{80} (1974), 27--41.

\bibitem{ShubICM}
M.~Shub, \emph{All, most, some differentiable dynamical systems},
in \emph{International Congress of Mathematicians. Vol.~III}
(Madrid, 2006), European Mathematical Society, Z\"urich, 2007, 99--120.
\href{https://doi.org/10.4171/022-3/5}{doi:10.4171/022-3/5}.

\bibitem{ShubSullivan1975}
M.~Shub and D.~Sullivan, \emph{Homology theory and dynamical systems},
Topology \textbf{14} (1975), 109--132.
\href{https://doi.org/10.1016/0040-9383(75)90022-1}{doi:10.1016/0040-9383(75)90022-1}.

\bibitem{Smale1967}
S.~Smale, \emph{Differentiable dynamical systems},
Bull. Amer. Math. Soc. \textbf{73} (1967), 747--817.
\href{https://doi.org/10.1090/S0002-9904-1967-11798-1}{doi:10.1090/S0002-9904-1967-11798-1}.

\bibitem{Smale1970}
S.~Smale, \emph{The $\Omega$-stability theorem}, in
\emph{Global Analysis} (Berkeley, Calif., 1968), Proc. Sympos. Pure Math.,
vol.~14, American Mathematical Society, Providence, RI, 1970, 289--297.

\bibitem{Thurston1998}
W.~P.~Thurston, \emph{Minimal stretch maps between hyperbolic surfaces},
preprint, 1998.
\href{https://arxiv.org/abs/math/9801039}{arXiv:math/9801039}.

\bibitem{WangWilkinsonSmaleFitting}
Z.~W.~Wang and A.~Wilkinson,
\emph{{Smale fittings of minimal entropy in dimension at least six}},
in progress.

\bibitem{WangWilkinsonRationalSurfaces}
Z.~W.~Wang and A.~Wilkinson,
\emph{{Entropy-minimizing Smale diffeomorphisms on rational surfaces}}, in progress.


\bibitem{Wielandt1950}
H.~Wielandt, \emph{Unzerlegbare, nicht negative Matrizen},
Math. Z. \textbf{52} (1950), 642--648.
\href{https://doi.org/10.1007/BF02230720}{doi:10.1007/BF02230720}.

\bibitem{Yomdin1987}
Y.~Yomdin, \emph{Volume growth and entropy}, Israel J. Math.
\textbf{57} (1987), 285--300.
\href{https://doi.org/10.1007/BF02766215}{doi:10.1007/BF02766215}.
\end{thebibliography}
\end{document}